\documentclass[11pt,reqno]{amsart}

\usepackage[T1]{fontenc}
\usepackage[utf8]{inputenc}
\usepackage{lmodern}
\usepackage{amsmath,amssymb,mathtools}
\DeclareMathOperator{\Log}{Log}
\usepackage{microtype}
\usepackage{hyperref}
\hypersetup{hidelinks}

\numberwithin{equation}{section}

\theoremstyle{plain}
\newtheorem{theorem}{Theorem}[section]
\newtheorem{lemma}[theorem]{Lemma}
\newtheorem{proposition}[theorem]{Proposition}
\newtheorem{corollary}[theorem]{Corollary}

\theoremstyle{definition}
\newtheorem{definition}[theorem]{Definition}
\newtheorem{example}[theorem]{Example}

\theoremstyle{remark}
\newtheorem{remark}[theorem]{Remark}

\makeatletter
\AtBeginDocument{\@ifundefined{r@tocindent4}{\@namedef{r@tocindent4}{0pt}}{}}
\def\l@paragraph{\@tocline{4}{0pt}{1pc}{9pc}{}}
\makeatother
\title[Regularization of Series by Integrating Extended Partial Sums]
{Regularization of Series by Integrating Extended Partial Sums}
\author{Joonwoo Park}

\begin{document}
\raggedbottom

\begin{abstract}
We introduce a regularization method based on the integration of partial sums continuously extended with respect to their truncation indices. The method incorporates transformations of the truncation indices and, where necessary, the contributions of the corresponding tails. We apply this approach to divergent series to recover representations of zeta-related functions outside the regions of convergence of their defining series. In combination with the Mellin transform, the proposed method yields various integral representations and identities. We further extend our approach to convergent and alternating series, investigate how the sums of conditionally convergent series depend on the arrangement of their terms, and explore its application to Möbius inversion.
\end{abstract}

\maketitle

\tableofcontents

\section{Introduction}\label{sec:introduction}

Divergent series are usually studied through the behavior
of their partial sums as $n\to\infty$.
Historically, mathematicians have employed this approach in various ways
to regularize divergent series and functions \cite{Hardy1991}.
However, the choice of the truncation index need not be restricted to $n$
itself. One may instead consider related partial sums.

The aim of this paper is to extend the conventional summation scheme by
allowing differently truncated partial sums through a generalized treatment of
the truncation index, and then to apply the proposed regularization method to
recover various functions otherwise defined via analytic continuation. In
Section~\ref{sec:alternating-series}, the same scheme is further applied to conditionally convergent series.

\begin{definition}\label{def:regularization}
Suppose that $f$ is integrable over $[-1,0]$.
We define the regularized limits by
\begin{equation}\label{eq:regularization}
    \lim_{x\to\infty}^{\mathrm{reg}} f(x)
    \coloneqq
    \int_{-1}^{0} f(x)\,dx
    =
    \int_{-1}^{0} f(-x-1)\,dx
    \coloneqq
    \lim_{x\to\infty}^{\mathrm{reg}} f(-x-1).
\end{equation}
\end{definition}

When either $f(x)$ or $f(-x-1)$ admits a finite
ordinary limit, we may use that limit directly
rather than apply the integral regularization
defined above.

The reflected expression $f(-x-1)$ arises naturally
from the substitution $x\mapsto -x-1$, which preserves
the interval of integration $[-1,0]$.

\begin{remark}\label{rem:symmetry}
Definition~\ref{def:regularization} directly gives the following symmetry relation.
\begin{equation}\label{eq:symmetry}
  \lim_{x\to\infty}^{\mathrm{reg}} f(x) = \lim_{x\to\infty}^{\mathrm{reg}} f(-x-1).
\end{equation}
\end{remark}

Let $\sum_{k=1}^{n} f(k)=S(n)$ denote the partial sum of a divergent
infinite series. According to the definition above, this series can be
regularized as follows:
\begin{equation}\label{eq:series-regularization}
  \lim_{n\to\infty}\sum_{k=1}^{n} f(k) = \int_{-1}^{0} S(n)\,dn.
\end{equation}

We formally decompose the infinite series into
a partial sum and its corresponding tail:
\begin{equation}\label{eq:split-series}
  \sum_{k=1}^{\infty} f(k)
  = \lim_{n\to\infty}\sum_{k=1}^{n} f(k)
  + \lim_{n\to\infty}\sum_{k=n+1}^{\infty} f(k).
\end{equation}

For divergent series, this decomposition is understood
formally until suitable extensions or regularizations
of the partial sum and the tail have been specified.
By appropriately adjusting the truncation so that the tail contribution vanishes, we can establish a consistent regularization convention under which
the regularized value of $\sum_{k=1}^{\infty} f(k)$ is given
by the integral over $[-1,0]$ of the analytically extended
partial sum $\sum_{k=1}^{n} f(k)$. Moreover, the method can also accommodate cases in which the tail contribution does not vanish.

In general, the regularized value may depend on
the choice of truncation point and the manner in
which the partial sum is continuously extended.

\begin{corollary}\label{cor:euler-mascheroni}
Under the proposed regularization scheme with
truncation index $n+1$, the harmonic series yields
the Euler--Mascheroni constant.
\begin{equation}\label{eq:gamma-series}
  \gamma = \lim_{n\to\infty}\sum_{k=1}^{n+1}\frac{1}{k}.
\end{equation}
\end{corollary}

\begin{example}\label{ex:digamma}
We use the digamma function, given by
\begin{equation}\label{eq:digamma}
  \psi(n)=\sum_{k=1}^{n-1}\frac{1}{k}-\gamma.
\end{equation}
Then,
\begin{equation}\label{eq:gamma-digamma}
  \lim_{n\to\infty}\sum_{k=1}^{n+1}\frac{1}{k}
  = \int_{-1}^{0}\psi(n+2)+\gamma\,dn = \gamma.
\end{equation}
\end{example}

Using the exponential function as a kernel instead of the digamma function, we obtain
\begin{equation}\label{eq:gamma-exponential}
\begin{aligned}
  \lim_{n\to\infty}\sum_{k=1}^{n+1}\frac{1}{k}
    &= \lim_{n\to\infty}\sum_{k=1}^{n+1}
       \int_{0}^{\infty}e^{-kx}\,dx \\
    &= \int_{0}^{\infty}\int_{-1}^{0}
       e^{-x}\frac{1-e^{-(n+1)x}}{1-e^{-x}}\,dn\,dx \\
    &= \int_{0}^{\infty}
       \left(\frac{1}{e^x-1}-\frac{e^{-x}}{x}\right)\,dx = \gamma.
\end{aligned}
\end{equation}

This agrees with the classical integral representation
of the Euler--Mascheroni constant
(see \cite[Eq.~(5.9.18)]{DLMF}).

The proof of Corollary~\ref{cor:euler-mascheroni}
is given in Section~\ref{subsubsec:exponential-kernels}.

\section{Divergent Series}
\label{sec:divergent-series}

\subsection{Regularization of Zeta-Type Series}
\label{subsec:zeta-functions}

The tail of the Riemann zeta series can be expressed
in terms of the Hurwitz zeta function.
Thus, by decomposing the series as in
\eqref{eq:split-series}, we obtain
\begin{equation}
    \zeta(s)
    = \sum_{k=1}^{n} k^{-s}
    + \zeta(s,n+1),
    \qquad s \neq 1.
\end{equation}

In the limit as $n \to \infty$, the regularization rule in
\eqref{eq:regularization} allows us to integrate both sides
with respect to $n$ over $[-1,0]$, resulting in the following identity.

\begin{equation}
\zeta(s)
=
\int_{-1}^{0}
\left(\sum_{k=1}^{n}k^{-s}\right)dn,
\qquad \operatorname{Re}(s)<1.
    \label{eq:zeta-function}
\end{equation}

The integral of $\zeta(s,n+1)$ over this interval
vanishes for $\operatorname{Re}(s)<1$ \cite{Broughan2002}.
Within the proposed regularization framework, this means
that the tail beginning at $n+1$ makes no contribution
to the regularized value of the zeta series.

The Hurwitz zeta function can be treated in the same manner
as the Riemann zeta function. For $\operatorname{Re}(s)<1$,
consider the analytically continued Hurwitz zeta function.
By choosing the cutoff at the term $n^{-s}$, we obtain
\begin{equation}
    \zeta(s,a)
    = \sum_{k=0}^{n-a}(a+k)^{-s}
    + \zeta(s,n+1),
    \qquad s\neq 1,
    \label{eq:hurwitz-zeta}
\end{equation}
where $n-a$ is a nonnegative integer.

As shown in \eqref{eq:hurwitz-zeta}, choosing $n^{-s}$
as the last term of the truncated series yields the
partial sum
\begin{equation}
    a^{-s}+(a+1)^{-s}+\cdots+n^{-s},
        \label{eq:hurwitz-zeta-series}
\end{equation}

whose tail is naturally expressed as $\zeta(s,n+1)$.

Furthermore, expressing \eqref{eq:hurwitz-zeta} in integral form for
$\operatorname{Re}(s)<1$, we obtain
\begin{equation}
    \zeta(s,a)
    = \frac{1}{\Gamma(s)}
    \int_{0}^{\infty}
    x^{s-1} e^{-ax}
    \frac{1-e^{-(n-a+1)x}}{1-e^{-x}}\,dx
    + \zeta(s,n+1),
    \quad 0<\operatorname{Re}(s)<1.
\end{equation}

By setting $a=n+1$, we observe that the integral term
vanishes. Thus, the integral term can be interpreted as the truncated
part of the Hurwitz zeta series, chosen so that the tail
contribution vanishes under the proposed regularization scheme.

According to the reasoning above, for zeta-type series
with unit spacing, such as the Hurwitz zeta series
with a finite starting point, choosing $n^{-s}$ as
the last term of the truncated series, regardless
of the starting point, ensures that the tail takes
the form $\zeta(s,n+1)$, whose contribution vanishes
under the proposed regularization scheme.

\begin{theorem}
\label{thm:cutoff-points}
Let $f\in C^1([-1,0];[0,\infty))$ be monotonic,
and assume that the relevant integrals and
interchanges of integration are justified.

Then the tail cancellation condition
\begin{equation}
    \int_{-1}^{0}\zeta(s,f(n))\,dn=0,
    \qquad \operatorname{Re}(s)<1,
\end{equation}
holds for all $s$ in this half-plane if and only if
\[
    f(n)=n+1
    \qquad\text{or}\qquad
    f(n)=-n.
\]

Consequently, the corresponding truncation points
$f(n)-1$ are $n$ and $-n-1$, respectively.
\end{theorem}

\begin{proof}
For $0<\operatorname{Re}(s)<1$, suppose that the order of
integration with respect to $n$ and $x$ can be interchanged.
Let $f(n)-1$ be the truncation point and $f(n)$ the starting
point of the tail, where
$f\in C^1([-1,0];\mathbb{R})$.

Using the Mellin integral representation of the Hurwitz zeta
function, we obtain
\begin{equation}
\begin{aligned}
    \int_{-1}^{0}\zeta(s,f(n))\,dn
    = \frac{1}{\Gamma(s)}
    \int_{0}^{\infty}x^{s-1}
    \left[
        \frac{1}{1-e^{-x}}
        \int_{-1}^{0}e^{-xf(n)}\,dn
        -\frac{1}{x}
    \right]dx.
\end{aligned}
\end{equation}

According to the tail cancellation condition, this integral
must vanish.

Furthermore, since $f(n)$ is independent of $s$, the
identity must hold throughout the strip
$0<\operatorname{Re}(s)<1$.
By the uniqueness theorem for the Mellin transform,
the integrand in square brackets must vanish,
provided the conditions of the theorem are satisfied.
Consequently,
\begin{equation}
    \int_{-1}^{0}e^{-xf(n)}\,dn
    = \frac{1-e^{-x}}{x}.
\end{equation}

The right-hand side can be written as
\[
    \frac{1-e^{-x}}{x}
    = \int_{0}^{1}e^{-xn}\,dn.
\]

For convenience, define $g(n)=f(-n)$ to transform
the interval of integration into $[0,1]$.
Then,
\begin{equation}
    \int_{0}^{1}e^{-xg(n)}\,dn
    = \int_{0}^{1}e^{-xn}\,dn.
\end{equation}

Differentiating both sides $k$ times with respect to $x$
and taking the limit as $x\to 0^+$, we obtain
\begin{equation}
\begin{aligned}
    \int_{0}^{1}g(n)^k\,dn
    &= \int_{0}^{1}(1-g(n))^k\,dn \\
    &= \int_{0}^{1}n^k\,dn \\
    &= \frac{1}{k+1}.
\end{aligned}
\end{equation}

Since $g$ is monotonic and has the same distribution
as the identity map on $[0,1]$, we obtain

\begin{equation}
    g(n)=n
    \qquad\text{or}\qquad
    g(n)=1-n.
\end{equation}

Conversely, for either $f(n)=n+1$ or $f(n)=-n$,
a change of variables yields
\[
    \int_{-1}^{0}\zeta(s,f(n))\,dn
    =\int_{0}^{1}\zeta(s,a)\,da.
\]

The latter integral vanishes for all
$\operatorname{Re}(s)<1$ \cite{Broughan2002}.

Thus, the tail cancellation condition extends
to the entire half-plane $\operatorname{Re}(s)<1$,
which completes the proof.

\end{proof}

For an application of the cutoff point $-n-1$,
see Paragraph~\ref{par:kernel-coth}.

We now consider zeta-type series with spacing other than unity,
defined by
\begin{equation}
    \zeta_q(s) \coloneqq
    \sum_{k=1}^{\infty} (qk)^{-s}
    = q^{-s}\zeta(s),
    \qquad q > 0.
\end{equation}

Choosing the truncation index as $h(n)/q$, we obtain
\begin{equation}
    \sum_{k=1}^{h(n)/q} (qk)^{-s}
    = q^{-s} \left[
        \zeta(s)
        - \zeta\left(s,\frac{h(n)}{q}+1\right)
    \right].
\end{equation}

According to the regularization scheme proposed in this paper,
the tail contribution is required to satisfy
\begin{equation}
    \int_{-1}^{0}
    q^{-s}\zeta\left(s,\frac{h(n)}{q}+1\right)
    \,dn = 0.
\end{equation}

\begin{corollary}
\label{cor:scaled-cutoff}
For a zeta-type series with spacing $q>0$,
the admissible truncation points are $qn$ and $-qn-q$,
under the assumptions of Theorem~\ref{thm:cutoff-points}.
\end{corollary}

\begin{proof}
The tail contribution is given by
\[
    q^{-s}\zeta\left(s,\frac{h(n)}{q}+1\right).
\]
Setting $f(n)=h(n)/q+1$, the tail cancellation
condition reduces to that of
Theorem~\ref{thm:cutoff-points}.

Thus, $f(n)=n+1$ or $f(n)=-n$, which yields
\[
    h(n)=qn
    \qquad\text{or}\qquad
    h(n)=-qn-q.
\]
\end{proof}

\begin{remark}
When the tail contribution is nonzero, the regularization scheme
retains it. By \eqref{eq:series-regularization} and
\eqref{eq:split-series}, the regularized sum is then given by
\[
\begin{aligned}
\left(\sum_{k=1}^{\infty} f(k)\right)_{\mathrm{reg}}
&= \int_{-1}^{0} \sum_{k=1}^{n} f(k)\,dn
 + \int_{-1}^{0} \sum_{k=1}^{\infty} f(k+n)\,dn \\
&= \int_{-1}^{0} \sum_{k=1}^{n} f(k)\,dn
 + \int_{0}^{\infty} f(t)\,dt .
\end{aligned}
\]
This formula applies whenever the integrals exist and the tail sum
may be integrated term by term. Indeed, the substitution \(t=k+n\)
maps \([-1,0]\) onto \([k-1,k]\), and these intervals cover
\([0,\infty)\). See Subsection~\ref{subsec:epstein-hurwitz} for an example.
\end{remark}

\subsection{Integral Representations of the Riemann Zeta Function via the Mellin Transform}
\label{subsec:mellin-representations}

In this subsection, we apply the proposed regularization
scheme to various functions and recover integral
representations of the Riemann zeta function
via the Mellin transform.

\subsubsection{General Mellin Transform Framework}
\label{subsubsec:mellin-framework}

It should be emphasized that the proposed regularization
scheme is applied to the divergence of the
Mellin-transformed partial sums as $n\to\infty$,
rather than to the convergence behavior of the
original kernel sums.

The resulting integral representations are then
constructed by integrating the analytically extended
partial sums with respect to $n$ over $[-1,0]$,
provided that the necessary interchange of
integrals is justified.

\begin{lemma}
\label{lem:mellin-regularization}
Let $\mathcal{M}\{f(x)\}(s)=\phi(s)$ be the Mellin
transform of $f(x)$, where $\phi(s)\neq 0$.

Suppose that the relevant Mellin transforms and
analytically extended partial sums exist, and that
the proposed regularization scheme applies.
If the order of integration can be interchanged,
then the Riemann zeta function admits the representation
\begin{equation}
    \zeta(s)=
    \frac{1}{\phi(s)}
    \int_{0}^{\infty}x^{s-1}
    \left[
        \int_{-1}^{0}
        \sum_{k=1}^{n}f(kx)\,dn
    \right]dx
    \label{eq:mellin-regularization}
\end{equation}
in the domain where the stated assumptions hold.

We assume that the chosen continuous extensions of the
partial sums are compatible with the Mellin transform,
so that the scaling identity remains valid for
nonintegral values of $n$.
\end{lemma}

\begin{proof}
By the scaling property of the Mellin transform,
we have
\begin{equation}
    \mathcal{M}\{f(kx)\}(s)
    =k^{-s}\phi(s).
\end{equation}

Consequently,
\begin{equation}
    \sum_{k=1}^{n}\mathcal{M}\{f(kx)\}(s)
    =\phi(s)\sum_{k=1}^{n}k^{-s}.
\end{equation}

Applying the regularization scheme defined in
\eqref{eq:regularization} as $n \to \infty$, we obtain
\begin{equation}
    \zeta(s)
    =\frac{1}{\phi(s)}
    \int_{-1}^{0}
    \left[
        \sum_{k=1}^{n}
        \mathcal{M}\{f(kx)\}(s)
    \right]dn.
\end{equation}

Using the definition of the Mellin transform
and interchanging the order of integration,
we obtain
\begin{equation}
\begin{aligned}
    \zeta(s)
    &=\frac{1}{\phi(s)}
    \int_{-1}^{0}
    \left[
        \sum_{k=1}^{n}
        \int_{0}^{\infty}
        x^{s-1}f(kx)\,dx
    \right]dn\\
    &=\frac{1}{\phi(s)}
    \int_{0}^{\infty}x^{s-1}
    \left[
        \int_{-1}^{0}
        \sum_{k=1}^{n}f(kx)\,dn
    \right]dx.
\end{aligned}
\end{equation}
\end{proof}

\begin{corollary}
\label{cor:hurwitz-mellin-regularization}
For the Hurwitz zeta function with truncation point $n$,
we obtain
\begin{equation}
    \zeta(s,a)
    = \frac{1}{\phi(s)}
    \int_{0}^{\infty} x^{s-1}
    \left[
        \int_{-1}^{0}
        \sum_{k=0}^{n-a} f((a+k)x)\,dn
    \right]dx,
\end{equation}
provided that the conditions of
Lemma~\ref{lem:mellin-regularization} are satisfied.
\end{corollary}

\begin{remark}
Although the Mellin transform of $e^{-x}$ converges for
$0<\operatorname{Re}(s)<\infty$, the regularization scheme
presented above is intended for the case in which the sum
of the individual Mellin transforms diverges.
Accordingly, we have focused on the strip
$0<\operatorname{Re}(s)<1$.
\end{remark}

\begin{remark}
For $\operatorname{Re}(s)>1$, the Riemann zeta function
can be decomposed as
\begin{equation}
    \sum_{k=1}^{n}k^{-s}
    =\zeta(s)-\zeta(s,n+1).
\end{equation}

Using the corresponding exponential kernels,
we have
\[
    \sum_{k=1}^{n}e^{-kx}
    =\frac{1}{e^x-1}
    -\frac{e^{-(n+1)x}}{1-e^{-x}}.
\]

Integrating with respect to $n$ over $[-1,0]$
then yields
\begin{equation}
\begin{aligned}
    &\int_{-1}^{0}
    \sum_{k=1}^{n}e^{-kx}\,dn\\
    &\quad=
    \frac{1}{e^x-1}
    -\int_{-1}^{0}
    \frac{e^{-(n+1)x}}{1-e^{-x}}\,dn\\
    &\quad=
    \frac{1}{e^x-1}-\frac{1}{x}.
\end{aligned}
\label{eq:hurwitz-tail-pole-subtraction}
\end{equation}

Thus, at the level of the Mellin kernel,
the integrated tail contribution acts as
a pole-subtraction term.

This calculation illustrates the importance
of performing the integration with respect
to $n$ before evaluating the resulting
Mellin integral. The initial representation
for $\operatorname{Re}(s)>1$ and the final
integral for $0<\operatorname{Re}(s)<1$
are connected through analytic continuation,
rather than through an unrestricted
interchange of integration.

This framework is not necessarily restricted to
this strip. The fundamental strip of the Mellin transform
can be shifted to the left by successively subtracting
the initial terms of the Taylor expansion of the input
function at the origin.

For instance, consider the modified input function
\begin{equation}
    f_m(x)
    \coloneqq
    e^{-x}
    - \sum_{j=0}^{m-1}\frac{(-x)^j}{j!},
    \qquad m\in\mathbb{N},\quad m\geq 1.
    \label{eq:mellin-modified-input}
\end{equation}
Its Mellin transform is given by
\begin{equation}
    \mathcal{M}[f_m](s)
    =
    \int_0^\infty x^{s-1}
    \left(
        e^{-x}
        - \sum_{j=0}^{m-1}\frac{(-x)^j}{j!}
    \right)\,dx
    =
    \Gamma(s),
    \label{eq:mellin-modified-gamma}
\end{equation}
which converges in the strip
\begin{equation}
    -m<\operatorname{Re}(s)<1-m.
    \label{eq:mellin-shifted-strip}
\end{equation}

Furthermore, by the scaling property of the Mellin
transform, we have
\begin{equation}
    \mathcal{M}[f_m(kx)](s)
    = k^{-s}\Gamma(s).
    \label{eq:mellin-modified-scaling}
\end{equation}
Thus, the sum of the individual Mellin transforms,
\begin{equation}
    \sum_{k=1}^{\infty}\mathcal{M}[f_m(kx)](s)
    =
    \Gamma(s)\sum_{k=1}^{\infty}k^{-s},
    \label{eq:mellin-modified-series}
\end{equation}
remains divergent throughout the corresponding strip.

This observation suggests that the proposed regularization
framework may also be extended to successive strips in
the left half-plane by appropriately modifying the input
function.
\end{remark}

\subsubsection{The Euler--Mascheroni constant}
\label{subsubsec:exponential-kernels}

\begin{proof}[Proof of Corollary~\ref{cor:euler-mascheroni}]
By the regularization scheme defined in
\eqref{eq:regularization}, for
$\operatorname{Re}(s)<1$, we obtain
\begin{equation}
\begin{aligned}
    \int_{-1}^{0}
    \sum_{k=1}^{n+1} k^{-s}\,dn
    &= \int_{-1}^{0}
    \left[
        \sum_{k=1}^{n} k^{-s}
        +(n+1)^{-s}
    \right]dn\\
    &= \zeta(s)
    +\int_{-1}^{0}(n+1)^{-s}\,dn\\
    &= \zeta(s)+\frac{1}{1-s}.
\end{aligned}
\end{equation}

Taking the limit as $s\to 1$, we obtain
\begin{equation}
\begin{aligned}
    \lim_{s\to 1}
    \left[
        \zeta(s)+\frac{1}{1-s}
    \right]
    &= \gamma.
\end{aligned}
\end{equation}
Thus, the regularized value of the harmonic series
with truncation index $n+1$ is $\gamma$.
\end{proof}

\subsubsection{Further Integral Representations}
\label{subsubsec:further-integrals}

\paragraph{\texorpdfstring{$\coth{x}$}{coth x}}
\label{par:kernel-coth}
In Theorem~\ref{thm:cutoff-points}, we showed that the cutoff
points for the Riemann zeta function are $n$ and $-n-1$.
Although the truncation point $n$ for the Riemann zeta
function is intuitively natural, the appearance of the
alternative truncation point $-n-1$ may seem less obvious.

For $0<s<1$, consider the following representation of
the Riemann zeta function with truncation point $n$,
obtained using $e^{-kx}$:
\begin{equation}
    \zeta(s)
    = \frac{1}{\Gamma(s)}
    \int_{0}^{\infty} x^{s-1}
    \left[
        \int_{-1}^{0}
        e^{-x}
        \frac{1-e^{-nx}}{1-e^{-x}}\,dn
    \right]dx.
    \label{eq:zeta-positive-cutoff}
\end{equation}

Making the substitution $n\mapsto -n-1$ in the inner
integral, we obtain
\begin{equation}
    \zeta(s)
    = -\frac{1}{\Gamma(s)}
    \int_{0}^{\infty} x^{s-1}
    \left[
        \int_{-1}^{0}
        \frac{1-e^{(n+1)x}}{1-e^x}\,dn
    \right]dx.
    \label{eq:zeta-negative-cutoff}
\end{equation}

Equation~\eqref{eq:zeta-positive-cutoff} is expressed
in terms of the finite sum
\[
    e^{-x}+e^{-2x}+\cdots+e^{-nx},
\]
which contains $n$ terms.

On the other hand, Equation~\eqref{eq:zeta-negative-cutoff}
is expressed in terms of
\[
    -\left[1+e^x+e^{2x}+\cdots+e^{nx}\right],
\]
which contains $n+1$ terms.

Thus, the alternative integral representation obtained
through the substitution $n\mapsto -n-1$ corresponds
to the truncation point $-n-1$.

Although the individual terms in
Equation~\eqref{eq:zeta-negative-cutoff} do not admit
convergent Mellin transforms due to their divergent
behavior, this expression arises naturally from
the regularization scheme proposed in this paper.

Adding Equations~\eqref{eq:zeta-positive-cutoff}
and~\eqref{eq:zeta-negative-cutoff} and simplifying,
we obtain
\begin{equation}
\begin{aligned}
    2\zeta(s)
    &= \frac{1}{\Gamma(s)}
    \int_{0}^{\infty} x^{s-1}
    \left[
        \int_{-1}^{0}
        \left(
            -1-2\sum_{k=1}^{n}\sinh(kx)
        \right)dn
    \right]dx\\
    &= \frac{1}{\Gamma(s)}
    \int_{0}^{\infty} x^{s-1}
    \left[
        \int_{-1}^{0}
        \left(
            -1
            -2\operatorname{csch}\left(\frac{x}{2}\right)
            \right.\right.\\
    &\qquad\left.\left.
            {}\times \sinh\left(\frac{nx}{2}\right)
            \sinh\left(\frac{(n+1)x}{2}\right)
        \right)dn
    \right]dx.
\end{aligned}
\label{eq:zeta-hyperbolic-sum}
\end{equation}

Consequently, we obtain
\begin{equation}
    \zeta(s)
    = \frac{1}{2\Gamma(s)}
    \int_{0}^{\infty} x^{s-1}
    \left[
        \coth\left(\frac{x}{2}\right)
        -\frac{2}{x}-1
    \right]dx.
    \label{eq:zeta-coth}
\end{equation}

This demonstrates that an alternative integral
representation of the Riemann zeta function can
also be obtained by employing the negative
truncation point $-n-1$.

\paragraph{\texorpdfstring{${1/(1+x)}$}{1/(1+x)}}
\label{par:kernel-rational-plus}

Taking $f(x)=1/(1+x)$ for
$0<\operatorname{Re}(s)<1$, we obtain the following
integral representation (cf.~\cite[Eq.~(2.9.2)]{Titchmarsh1986}):
\begin{equation}
\begin{aligned}
    \zeta(s)
    &= \frac{\sin(\pi s)}{\pi}
    \int_{0}^{\infty} x^{s-1}
    \left[
        \int_{-1}^{0}
        \sum_{k=1}^{n}\frac{1}{1+kx}\,dn
    \right]dx\\
    &= \frac{\sin(\pi s)}{\pi}
    \int_{0}^{\infty} x^{s-2}
    \left[
        \int_{-1}^{0}
        \left(
            \psi\left(n+\frac{1}{x}+1\right)
            -\psi\left(1+\frac{1}{x}\right)
        \right)dn
    \right]dx\\
    &= \frac{\sin(\pi s)}{\pi}
    \int_{0}^{\infty} x^{s-2}
    \left[
        \log\left(\frac{1}{x}\right)
        -\psi\left(1+\frac{1}{x}\right)
    \right]dx.
\end{aligned}
\label{eq:zeta-digamma}
\end{equation}

\paragraph{\texorpdfstring{${1/(1+x^2)}$}{1/(1+x²)}}
\label{par:kernel-rational-quadratic}

Taking $f(x)=1/(1+x^2)$ for
$0<\operatorname{Re}(s)<1$, we obtain the following
integral representation:

\begin{equation}
\begin{aligned}
    \zeta(s)
    &= \frac{2\sin(\pi s/2)}{\pi}
    \int_{0}^{\infty} x^{s-1}
    \left[
        \int_{-1}^{0}
        \sum_{k=1}^{n}
        \frac{1}{1+(kx)^2}\,dn
    \right]dx\\
    &= \frac{2\sin(\pi s/2)}{\pi}
    \int_{0}^{\infty} x^{s-1}
    \left[
        \int_{-1}^{0}\frac{i}{2x}
        \left(
        \begin{aligned}
            &-\psi\left(n+1-\frac{i}{x}\right)\\
            &+\psi\left(n+1+\frac{i}{x}\right)\\
            &+\psi\left(1-\frac{i}{x}\right)
            -\psi\left(1+\frac{i}{x}\right)
        \end{aligned}
        \right)dn
    \right]dx\\
    &= \frac{2\sin(\pi s/2)}{\pi}
    \int_{0}^{\infty} x^{s-1}
    \left[
        \frac{\pi}{2x}\coth\left(\frac{\pi}{x}\right)
        -\frac{1}{2}-\frac{\pi}{2x}
    \right]dx.
\end{aligned}
\label{eq:zeta-rational-quadratic}
\end{equation}

\paragraph{\texorpdfstring{${1/(1-x)}$}{1/(1-x)}}
\label{par:kernel-rational-minus}
Taking $f(x)=1/(1-x)$ for
$0<\operatorname{Re}(s)<1$, with the value at
$s=1/2$ understood by continuity, we obtain
the following integral representation:
\begin{equation}
\begin{aligned}
    \zeta(s)
    &= \frac{\tan(\pi s)}{\pi}
    \operatorname{PV}\!\int_{0}^{\infty}x^{s-1}
    \left[
        \operatorname{PV}\!\int_{-1}^{0}
        \sum_{k=1}^{n}\frac{1}{1-kx}\,dn
    \right]dx\\
    &= \frac{\tan(\pi s)}{\pi}
    \operatorname{PV}\!\int_{0}^{\infty}x^{s-2}
    \left[
        \operatorname{PV}\!\int_{-1}^{0}
        \left(
            \psi\left(1-\frac{1}{x}\right)
            -\psi\left(n+1-\frac{1}{x}\right)
        \right)dn
    \right]dx\\
    &= \frac{\tan(\pi s)}{\pi}
    \operatorname{PV}\!\int_{0}^{\infty}x^{s-2}
    \left[
        \log x+\psi\left(1-\frac{1}{x}\right)
    \right]dx.
\end{aligned}
\label{eq:zeta-rational-pv}
\end{equation}

\begin{proof}[Proof of \eqref{eq:zeta-rational-pv}]
Making the substitution $t=1/x$, we obtain
\begin{equation}
    I(s)=\operatorname{PV}\int_0^\infty
    t^{-s}\left[\psi(1-t)-\log t\right]dt.
\end{equation}

Using the recurrence and reflection formulas
for the digamma function,
\[
    \psi(1-t)
    =\psi(1+t)-\frac{1}{t}
    +\pi\cot(\pi t),
\]
we can write
\begin{equation}
\begin{aligned}
    I(s)
    &=\int_0^\infty t^{-s}
    \left[\psi(1+t)-\log t\right]dt\\
    &\quad+\operatorname{PV}\int_0^\infty
    t^{-s}\left[
        \pi\cot(\pi t)-\frac{1}{t}
    \right]dt.
\end{aligned}
\end{equation}

By \eqref{eq:zeta-digamma}, the first integral is
\[
    -\frac{\pi\zeta(s)}{\sin(\pi s)}.
\]

For the second integral, the partial fraction expansion
\[
    \pi\cot(\pi t)-\frac{1}{t}
    =2t\sum_{k=1}^{\infty}\frac{1}{t^2-k^2}
\]
gives, initially for $1<\operatorname{Re}(s)<2$,
\[
\begin{aligned}
    &\operatorname{PV}\int_0^\infty t^{-s}
    \left[\pi\cot(\pi t)-\frac{1}{t}\right]dt\\
    &\qquad=\pi\cot\left(\frac{\pi s}{2}\right)
    \zeta(s).
\end{aligned}
\]

By analytic continuation, this identity also holds
for $0<\operatorname{Re}(s)<1$.
Using the functional equation of the Riemann
zeta function, we obtain
\[
\begin{aligned}
    \pi\cot\left(\frac{\pi s}{2}\right)\zeta(s)
    &=(2\pi)^s\Gamma(1-s)
    \cos\left(\frac{\pi s}{2}\right)\zeta(1-s).
\end{aligned}
\]

Consequently,
\begin{equation}
\begin{aligned}
    I(s)
    &=-\frac{\pi\zeta(s)}{\sin(\pi s)}
    +(2\pi)^s\Gamma(1-s)
    \cos\left(\frac{\pi s}{2}\right)\zeta(1-s)\\
    &=\pi\zeta(s)\cot(\pi s).
\end{aligned}
\end{equation}

Therefore,
\[
    \zeta(s)=\frac{\tan(\pi s)}{\pi}I(s),
\]
with the value at $s=1/2$ understood by continuity.
\end{proof}

\begin{remark}[An alternative contour argument]
An alternative derivation can be obtained without
taking the Cauchy principal value of the inner integral.

Integrating the analytically extended partial sum
with respect to $n$, and retaining the complex
logarithm, gives
\[
    \int_{-1}^{0}
    \sum_{k=1}^{n}\frac{1}{1-kx}\,dn
    =\frac{1}{x}
    \left[
        \Log(-x)+\psi\left(1-\frac{1}{x}\right)
    \right],
\]
where the logarithm is defined by analytic continuation
from the upper half-plane.

Consider
\[
    F_s(z)=z^{s-2}
    \left[
        \Log(-z)+\psi\left(1-\frac{1}{z}\right)
    \right],
    \qquad 0<\operatorname{Re}(s)<1.
\]

We choose $0<\arg z<\pi$, so that
\[
    \Log(-z)=\Log z-i\pi.
\]

On the negative real axis, the substitution $z=-t$
and \eqref{eq:zeta-digamma} give
\begin{equation}
\begin{aligned}
    \int_{-\infty}^{0}F_s(x+i0)\,dx
    &=e^{i\pi s}\int_0^\infty t^{s-2}
    \left[
        \log t+\psi\left(1+\frac{1}{t}\right)
    \right]dt\\
    &=-e^{i\pi s}
    \frac{\pi\zeta(s)}{\sin(\pi s)}.
\end{aligned}
\end{equation}

The function $F_s(z)$ has simple poles at $z=1/k$,
where $k$ is a positive integer, with residues
\[
    \operatorname{Res}_{z=1/k}F_s(z)=-k^{-s}.
\]

Consider a contour in the upper half-plane, with
small semicircular indentations above these poles.
The contributions from the large semicircle and
the small circle about the origin vanish in the limit.

On the positive real axis, the boundary value is
\[
    F_s(x+i0)
    =x^{s-2}
    \left[
        \log x+\psi\left(1-\frac{1}{x}\right)
        -i\pi
    \right].
\]

The clockwise indentations contribute
$i\pi k^{-s}$ at each pole. Setting
$\varepsilon_N=(N+1/2)^{-1}$, the remaining
imaginary contributions satisfy
\begin{equation}
\begin{aligned}
    &\lim_{N\to\infty}
    \left[
        \sum_{k=1}^{N}k^{-s}
        -\int_{\varepsilon_N}^{\infty}
        x^{s-2}\,dx
    \right]\\
    &\qquad=
    \lim_{N\to\infty}
    \left[
        \sum_{k=1}^{N}k^{-s}
        -\frac{(N+1/2)^{1-s}}{1-s}
    \right]
    =\zeta(s).
\end{aligned}
\end{equation}

Consequently, the residue theorem yields
\[
    0=
    -e^{i\pi s}\frac{\pi\zeta(s)}{\sin(\pi s)}
    +I(s)+i\pi\zeta(s).
\]

Therefore,
\begin{equation}
\begin{aligned}
    I(s)
    &=\pi\zeta(s)
    \left[
        \frac{e^{i\pi s}}{\sin(\pi s)}-i
    \right]\\
    &=\pi\zeta(s)\cot(\pi s),
\end{aligned}
\end{equation}
which agrees with \eqref{eq:zeta-rational-pv}.
\end{remark}

\paragraph{\texorpdfstring{${\sin x}$}{sin x}}
\label{par:kernel-sin}

Taking $f(x)=\sin x$ for
$0<\operatorname{Re}(s)<1$, we obtain
the following integral representation:
\begin{equation}
\begin{aligned}
    \zeta(s)
    &= \frac{1}{\Gamma(s)\sin(\pi s/2)}
    \operatorname{PV}\int_{0}^{\infty}x^{s-1}
    \left[
        \int_{-1}^{0}
        \sum_{k=1}^{n}\sin(kx)\,dn
    \right]dx\\
    &= \frac{1}{\Gamma(s)\sin(\pi s/2)}
    \operatorname{PV}\int_{0}^{\infty}x^{s-1}
    \left[
        \int_{-1}^{0}
        \frac{
            \sin(nx/2)\sin((n+1)x/2)
        }{\sin(x/2)}\,dn
    \right]dx\\
    &= \frac{1}{\Gamma(s)\sin(\pi s/2)}
    \operatorname{PV}\int_{0}^{\infty}x^{s-1}
    \left[
        \frac{1}{2}\cot\left(\frac{x}{2}\right)
        -\frac{1}{x}
    \right]dx.
\end{aligned}
\label{eq:zeta-sine}
\end{equation}

The cotangent partial-fraction expansion related
to this representation is well known
(cf.~\cite[Eq.~(4.22.3)]{DLMF}).

\paragraph{\texorpdfstring{${\cos x}$}{cos x}}
\label{par:kernel-cos}

For $a>0$ and $0<\operatorname{Re}(s)<1$,
the Mellin transform of $\cos(ax)$ is given by
\[
    \phi(s)
    =a^{-s}\Gamma(s)\cos\left(\frac{\pi s}{2}\right).
\]

Formally applying the proposed regularization scheme,
we obtain
\begin{equation}
\begin{aligned}
    &a^{-s}\Gamma(s)
    \cos\left(\frac{\pi s}{2}\right)\zeta(s)\\
    &\quad\overset{\mathrm{formal}}{=}
    \int_{0}^{\infty}x^{s-1}
    \left[
        \int_{-1}^{0}
        \sum_{k=1}^{n}\cos(akx)\,dn
    \right]dx\\
    &\quad=
    \int_{0}^{\infty}x^{s-1}
    \left[
        \int_{-1}^{0}
        \frac{
            \sin\left(\frac{nax}{2}\right)
            \cos\left(\frac{(n+1)ax}{2}\right)
        }{
            \sin\left(\frac{ax}{2}\right)
        }\,dn
    \right]dx\\
    &\quad\overset{?}{=}
    -\frac{1}{2}
    \int_{0}^{\infty}x^{s-1}\,dx.
\end{aligned}
\label{eq:zeta-cosine}
\end{equation}

For $ax/(2\pi)\notin\mathbb{Z}$,
the analytically extended finite sum satisfies
\[
    \sum_{k=1}^{n}\cos(akx)
    =\frac{
        \sin\left((n+\frac12)ax\right)
    }{
        2\sin\left(\frac{ax}{2}\right)
    }-\frac12.
\]
Consequently,
\begin{equation}
    \int_{-1}^{0}
    \sum_{k=1}^{n}\cos(akx)\,dn
    =-\frac12.
    \label{eq:cosine-regularization}
\end{equation}

This result reproduces, under the regularization
scheme proposed in this paper, the classical
formal identity attributed to Euler,
\[
    \sum_{k=1}^{\infty}\cos(k\theta)
    =-\frac12,
    \qquad \theta\notin2\pi\mathbb{Z},
\]
as discussed by Hardy
\cite[Chap.~I, Sec.~1.2, Eq.~(1.2.3)]{Hardy1991}.

However, the final integral in
\eqref{eq:zeta-cosine} diverges for every $s$.
Thus, the interchange of integration cannot be
justified by the pointwise evaluation of the
inner integral alone. The apparent discrepancy is related to the
distributional interpretation of the cosine series.

By Poisson's summation formula
\cite[Sec.~1.8(iv), Eq.~(1.8.14)]{DLMF},
we obtain the distributional identity
\begin{equation}
    \sum_{k=1}^{\infty}\cos(kax)
    =-\frac12
    +\frac{\pi}{a}
    \sum_{m\in\mathbb{Z}}
    \delta\left(x-\frac{2\pi m}{a}\right),
    \label{eq:cosine-dirac-comb}
\end{equation}
where the equality is understood in the
sense of distributions.

The Dirac delta contributions are concentrated
at $ax/(2\pi)\in\mathbb{Z}$, whereas the regularized
cosine series takes the value $-1/2$ away from
these points.

These distributional contributions must be
distinguished from the pointwise evaluation of
the analytically extended finite sum.

To recover the Mellin transform representation,
let
\[
    R_N=\frac{2\pi}{a}\left(N+\frac12\right).
\]

Using the distributional identity
\eqref{eq:cosine-dirac-comb}, we obtain
\begin{equation}
\begin{aligned}
    &\lim_{N\to\infty}
    \int_0^{R_N} x^{s-1}
    \left[
        -\frac12
        +\frac{\pi}{a}
        \sum_{m=1}^{\infty}
        \delta\left(x-\frac{2\pi m}{a}\right)
    \right]dx\\
    &\quad=
    \lim_{N\to\infty}
    \left[
        \frac{\pi}{a}
        \sum_{m=1}^{N}
        \left(\frac{2\pi m}{a}\right)^{s-1}
        -\frac{R_N^s}{2s}
    \right]\\
    &\quad=
    \frac12\left(\frac{2\pi}{a}\right)^s
    \lim_{N\to\infty}
    \left[
        \sum_{m=1}^{N}m^{s-1}
        -\frac{(N+1/2)^s}{s}
    \right]\\
    &\quad=
    \frac12\left(\frac{2\pi}{a}\right)^s
    \zeta(1-s)\\
    &\quad=
    a^{-s}\Gamma(s)
    \cos\left(\frac{\pi s}{2}\right)\zeta(s),
\end{aligned}
\label{eq:cosine-dirac-mellin}
\end{equation}
for $0<\operatorname{Re}(s)<1$,
where the last equality follows from the
functional equation of the Riemann zeta function.

Thus, the distributional representation,
together with the appropriate cutoff,
recovers the expected Mellin transform result.

\paragraph{\texorpdfstring{${e^{iax}}$}{exp(iax)}}
\label{par:kernel-exp-imaginary}

For $a>0$ and $0<\operatorname{Re}(s)<1$,
the Mellin transform of $e^{iax}$ is given by
\[
    \phi(s)
    =a^{-s}e^{i\pi s/2}\Gamma(s).
\]

Formally applying the proposed regularization scheme,
we obtain
\begin{equation}
\begin{aligned}
    &a^{-s}e^{i\pi s/2}\Gamma(s)\zeta(s)\\
    &\quad\overset{\mathrm{formal}}{=}
    \int_0^\infty x^{s-1}
    \left[
        \int_{-1}^{0}
        \sum_{k=1}^{n}e^{iakx}\,dn
    \right]dx\\
    &\quad\overset{\mathrm{formal}}{=}
    \int_0^\infty x^{s-1}
    \left[
        -\frac{1}{e^{iax}-1}
        +\frac{1}{iax}-1
    \right]dx.
\end{aligned}
\label{eq:zeta-complex-exponential-formal}
\end{equation}

The integrand can be decomposed as
\[
    -\left[
        \frac{1}{e^{iax}-1}
        -\frac{1}{iax}
    \right]-1.
\]

The first term is related to the classical
Mellin integral representation through the
imaginary scaling factor $ia$.

Although the divergent integral
\[
    -\int_0^\infty x^{s-1}\,dx
\]
cannot be evaluated directly, the following formal result
can be obtained using \eqref{eq:zeta-cosine}.

\[
\begin{aligned}
    &-a^{-s}e^{-i\pi s/2}\Gamma(s)\zeta(s)\\
    &\quad
    +2a^{-s}\Gamma(s)
    \cos\left(\frac{\pi s}{2}\right)\zeta(s)\\
    &=a^{-s}e^{i\pi s/2}\Gamma(s)\zeta(s),
\end{aligned}
\]
which agrees with the expected Mellin transform.

Strictly speaking, however, this expression cannot be evaluated
independently by directly substituting the cosine representation
\eqref{eq:zeta-cosine}.
Indeed, the inner integral in \eqref{eq:zeta-cosine}
evaluates to $-1/2$, independently of the parameter
$a$ appearing in the Mellin kernel.
The full distributional cosine representation, however, involves
the contributions described by the Dirac comb in
\eqref{eq:cosine-dirac-comb}.

Alternatively, by decomposing the complex exponential
into its sine and cosine components before integration
with respect to $n$, we have
\[
    \sum_{k=1}^{n}e^{iakx}
    =\sum_{k=1}^{n}\cos(akx)
    +i\sum_{k=1}^{n}\sin(akx).
\]

Using the corresponding Mellin transform representations
of the cosine and sine components, we recover
\begin{equation}
\begin{aligned}
    &a^{-s}\Gamma(s)\zeta(s)
    \left[
        \cos\left(\frac{\pi s}{2}\right)
        +i\sin\left(\frac{\pi s}{2}\right)
    \right]\\
    &\qquad=
    a^{-s}e^{i\pi s/2}\Gamma(s)\zeta(s),
\end{aligned}
\label{eq:zeta-complex-exponential}
\end{equation}
which agrees with the expected result.

This example illustrates that additional care is
required when the interchange of integration is
not justified. In particular, evaluating the inner
integral first may lead to a divergent outer
integral, whereas treating the sine and cosine
components separately allows the expected Mellin
transform result to be recovered under the
appropriate convergence interpretations.

\subsection{Integral Representations Involving Fractional Calculus}
\label{subsec:fractional-calculus}

We consider the kernel
$f_k(x)=\dfrac{d^a}{dx^a}e^{-kx}$.
The purpose of introducing this kernel is to modify
the conventional Mellin integral representation
involving $\Gamma(s)\zeta(s)$ so as to obtain a
representation involving $\Gamma(s+a)\zeta(s)$.

By introducing an appropriate factor $x^a$ into
the integrand, the domain of convergence can be
shifted while retaining a representation applicable
in the critical strip $0<\operatorname{Re}(s)<1$.

Using a fractional-calculus formulation based on
fractional integration, we consider the relation
\begin{equation}
    f_k(x)=\frac{d^a}{dx^a}e^{-kx}
    =D^a e^{-kx}
    =(-k)^a e^{-kx},
    \label{eq:fractional-exponential}
\end{equation}
under a suitable definition of the fractional
derivative \cite[p.~38]{Herrmann2018}.

The corresponding finite sum can be expressed in terms
of the Lerch transcendent as follows:

\begin{equation}
\begin{aligned}
    \sum_{k=1}^{n}(-k)^a e^{-kx}
    = e^{i\pi a}\left[
        \operatorname{Li}_{-a}(e^{-x})
        -e^{-(n+1)x}
        \Phi(e^{-x},-a,n+1)
    \right],
\end{aligned}
\label{eq:fractional-lerch-sum}
\end{equation}
where $\Phi(z,s,v)$ denotes the Lerch transcendent,
and the principal branch is used for $(-k)^a$.
The right-hand side provides an analytic extension
of the finite sum with respect to $n$.

Integrating the Lerch term with respect to $n$
over $[-1,0]$ and setting $t=n+1$, we obtain
\begin{equation}
\begin{aligned}
    &\int_{-1}^{0}
    e^{-(n+1)x}\Phi(e^{-x},-a,n+1)\,dn\\
    &\quad=\int_{0}^{1}
    e^{-tx}\Phi(e^{-x},-a,t)\,dt\\
    &\quad=\sum_{m=0}^{\infty}
    \int_{0}^{1}(m+t)^a e^{-(m+t)x}\,dt\\
    &\quad=\sum_{m=0}^{\infty}
    \int_{m}^{m+1}u^a e^{-ux}\,du\\
    &\quad=\int_{0}^{\infty}u^a e^{-ux}\,du\\
    &\quad=\frac{\Gamma(a+1)}{x^{a+1}},
    \qquad \operatorname{Re}(a)>-1.
\end{aligned}
\label{eq:fractional-lerch-integral}
\end{equation}

Consequently, integrating
\eqref{eq:fractional-lerch-sum} over $[-1,0]$
yields
\begin{equation}
\begin{aligned}
    &\int_{-1}^{0}
    \sum_{k=1}^{n}(-k)^a e^{-kx}\,dn\\
    &\quad=e^{i\pi a}\left[
        \operatorname{Li}_{-a}(e^{-x})
        -\frac{\Gamma(a+1)}{x^{a+1}}
    \right].
\end{aligned}
\label{eq:fractional-regularized-sum}
\end{equation}

On the other hand, the Mellin transform gives
\[
    \int_{0}^{\infty}
    x^{s+a-1}(-k)^a e^{-kx}\,dx
    =e^{i\pi a}\Gamma(s+a)k^{-s},
\]
provided that $\operatorname{Re}(s+a)>0$.

Applying the regularization scheme in
\eqref{eq:regularization}, together with
\eqref{eq:fractional-regularized-sum}, we obtain
\begin{equation}
\begin{aligned}
    \Gamma(s+a)\zeta(s)
    &=e^{-i\pi a}
    \int_{0}^{\infty}x^{s+a-1}
    \left[
        \int_{-1}^{0}
        \sum_{k=1}^{n}(-k)^a e^{-kx}\,dn
    \right]dx\\
    &=\int_{0}^{\infty}x^{s-1}
    \left[
        x^a\operatorname{Li}_{-a}(e^{-x})
        -\frac{\Gamma(a+1)}{x}
    \right]dx,
\end{aligned}
\label{eq:zeta-fractional-polylog}
\end{equation}
for
\[
    \operatorname{Re}(a)>-1,
    \qquad
    -\operatorname{Re}(a)<\operatorname{Re}(s)<1.
\]

For comparison, the classical Mellin transform
identity for the polylogarithm is given in
\cite[Appendix, Theorem~12]{Vepstas2012}.
The present derivation instead proceeds from
the analytically extended finite sum and its
integration over $[-1,0]$. The resulting subtraction
term allows the integral representation to extend
into the region $\operatorname{Re}(s)<1$.

\begin{remark}
\label{rem:zeta-derivative-zero}
Let $\rho$ be a nontrivial zero of the Riemann
zeta function, with $0<\operatorname{Re}(\rho)<1$.

Although $s+a=0$ lies on the boundary of the
general convergence region of
\eqref{eq:zeta-fractional-polylog}, the integral
converges when $s=\rho$ and $a=-\rho$.

Indeed, the expansion
\[
    \operatorname{Li}_{\rho}(e^{-x})
    =\Gamma(1-\rho)x^{\rho-1}
    +\zeta(\rho)
    -\zeta(\rho-1)x+O(x^2)
\]
shows that the potentially divergent term
vanishes since $\zeta(\rho)=0$.

Fixing $a=-\rho$ and taking the limit as
$s\to\rho$ from within the convergence region,
we obtain
\[
\begin{aligned}
    \lim_{s\to\rho}\Gamma(s-\rho)\zeta(s)
    &=\lim_{s\to\rho}
    \frac{\zeta(s)}{s-\rho}\\
    &=\zeta'(\rho).
\end{aligned}
\]

Consequently,
\begin{equation}
    \zeta'(\rho)
    =\int_{0}^{\infty}
    \left[
        \frac{\operatorname{Li}_{\rho}(e^{-x})}{x}
        -\Gamma(1-\rho)x^{\rho-2}
    \right]dx.
    \label{eq:zeta-derivative-polylog}
\end{equation}

This evaluation at
$a=-\rho$ differs from taking the limit
$a\to-\rho$ while keeping $s=\rho$ fixed.
In the latter case, the integral vanishes
throughout the interior of its convergence
region, and the limit cannot be interchanged
with integration due to the lack of uniform
convergence near $x=0$.
\end{remark}

\begin{remark}
The present framework may also be extended to fractional
derivatives of other functions, including trigonometric
functions, potentially leading to further integral
representations involving the polylogarithm and
the Riemann zeta function.

However, such extensions require further consideration of
the domains of convergence, branch choices, and the treatment
of singularities.
A detailed investigation of these cases is left for
future work.
\end{remark}

\subsection{Power Sums and Bernoulli Polynomials}
\label{subsec:power-sums}
Faulhaber's formula can be expressed in terms of
Bernoulli polynomials as follows:
\begin{equation}
    \sum_{k=1}^{n}k^a
    =\frac{B_{a+1}(n+1)-B_{a+1}(1)}{a+1},
    \qquad a\in\mathbb{Z}_{\geq 0}.
    \label{eq:faulhaber-bernoulli}
\end{equation}

Applying the regularization scheme proposed in this
paper, we integrate both sides with respect to $n$
over $[-1,0]$.

Since the Bernoulli polynomials satisfy (see \cite[Eq.~(24.13.2)]{DLMF})
\begin{equation}
    \int_{-1}^{0}B_{a+1}(n+1)\,dn
    =\int_{0}^{1}B_{a+1}(t)\,dt
    =0,
\end{equation}
we obtain
\begin{equation}
\begin{aligned}
    \int_{-1}^{0}
    \sum_{k=1}^{n}k^a\,dn
    &=-\frac{B_{a+1}(1)}{a+1}\\
    &=\zeta(-a).
\end{aligned}
\label{eq:zeta-bernoulli}
\end{equation}

Thus, the proposed regularization scheme recovers
the classical values of the Riemann zeta function
at nonpositive integers.

The above result can also be extended to complex exponents.
For $a\in\mathbb{C}$ with $\operatorname{Re}(a)>-1$,
the analytically continued partial sum can be expressed
in terms of the Hurwitz zeta function as
\begin{equation}
    \sum_{k=1}^{n}k^a
    =\zeta(-a)-\zeta(-a,n+1).
\end{equation}
Since
\[
    \int_{-1}^{0}\zeta(-a,n+1)\,dn=0,
\]
the proposed regularization scheme again yields
\[
    \int_{-1}^{0}\sum_{k=1}^{n}k^a\,dn
    =\zeta(-a).
\]
Thus, the result extends naturally to complex exponents
through the analytic continuation of the Hurwitz zeta function.

\subsection{Integral Representations of the Epstein--Hurwitz Zeta Function}
\label{subsec:epstein-hurwitz}

So far, we have considered zeta-type series with
linearly spaced terms, as discussed in Subsection~\ref{subsec:zeta-functions}.
By choosing appropriate truncation points, we have
shown that the tail contributions vanish, allowing
the regularized values to be obtained by integrating
the analytically extended partial sums over $[-1,0]$.

In this subsection, we consider a class of series
whose terms are not linearly spaced and for which
the tail contributions do not necessarily vanish.
Using the Epstein--Hurwitz zeta function as an example,
we illustrate how the proposed regularization scheme
can be applied when the tail contribution must be
retained.

The one-dimensional Epstein--Hurwitz zeta function
is defined by \cite{Elizalde2012}

\begin{equation}
    \zeta_{\mathrm{EH}}(s;b^2)
    \coloneqq \sum_{k=1}^{\infty}
    \frac{1}{(k^2+b^2)^s},
    \qquad b>0,\quad
    \operatorname{Re}(s)>\frac12.
    \label{eq:epstein-hurwitz}
\end{equation}

To evaluate the partial-sum contribution, we
consider the Mellin transform
\begin{equation}
    \int_0^\infty
    \frac{x^{s-1}}{1+(k^2+b^2)x}\,dx
    =
    \frac{\pi}{\sin(\pi s)}
    (k^2+b^2)^{-s},
    \qquad 0<\operatorname{Re}(s)<1.
    \label{eq:epstein-hurwitz-mellin}
\end{equation}

For convenience, we introduce
\begin{equation}
    \beta_b(x)\coloneqq
    \sqrt{b^2+\frac{1}{x}},
    \qquad x>0,\quad b>0.
    \label{eq:epstein-hurwitz-beta}
\end{equation}

Using the recurrence relation of the digamma
function, we obtain
\begin{equation}
\begin{aligned}
    \mathcal{S}(n,x;b)
    &\coloneqq
    \sum_{k=1}^{n}
    \frac{1}{1+(k^2+b^2)x}\\
    &=\frac{1}{2ix\beta_b(x)}
    \Big[
        \psi(n+1-i\beta_b(x))\\
    &\qquad
        -\psi(n+1+i\beta_b(x))\\
    &\qquad
        -\psi(1-i\beta_b(x))
        +\psi(1+i\beta_b(x))
    \Big].
\end{aligned}
\label{eq:epstein-hurwitz-digamma}
\end{equation}

Although the sum is initially defined for
positive integers $n$, the digamma representation
provides its analytic extension in $n$.

Accordingly, we define the corresponding
partial-sum and tail contributions by
\begin{equation}
\begin{aligned}
    S_s(n;b)
    &\coloneqq
    \frac{\sin(\pi s)}{\pi}
    \int_0^\infty
    x^{s-1}\mathcal{S}(n,x;b)\,dx,\\
    T_s(n;b)
    &\coloneqq
    \sum_{k=0}^{\infty}
    [(n+1+k)^2+b^2]^{-s},
\end{aligned}
\label{eq:epstein-hurwitz-split}
\end{equation}

where $S_s(n;b)$ denotes the analytically
extended partial sum.

Returning to the decomposition in \eqref{eq:split-series},
we apply the proposed integration procedure to both
the analytically extended partial sum and its tail.

In particular, the tail contribution $T_s(n;b)$
does not vanish. By integrating over $[-1,0]$
and using the substitution $u=t^2/b^2$,
together with Euler's beta integral, we obtain
\begin{equation}
\begin{aligned}
    \int_{-1}^{0} T_s(n;b)\,dn
    &=\int_{-1}^{0}
    \sum_{k=0}^{\infty}
    [(n+1+k)^2+b^2]^{-s}\,dn\\
    &=\int_0^\infty (t^2+b^2)^{-s}\,dt\\
    &=\frac{b^{1-2s}}{2}
    B\left(\frac12,s-\frac12\right)\\
    &=\frac{\sqrt{\pi}\,
    \Gamma(s-\frac12)}
    {2\Gamma(s)}b^{1-2s},
\end{aligned}
\label{eq:epstein-hurwitz-tail-integral}
\end{equation}
where $b>0$ and $\operatorname{Re}(s)>\frac12$.

Although the integral in
\eqref{eq:epstein-hurwitz-tail-integral}
converges only for $\operatorname{Re}(s)>1/2$,
its expression in terms of gamma functions
admits a meromorphic continuation.
Consequently, the resulting representation
\eqref{eq:epstein-hurwitz-simplified}
extends to $0<\operatorname{Re}(s)<1$,
except at the pole $s=1/2$.

Combining the two contributions gives
\begin{equation}
\begin{aligned}
\zeta_{\mathrm{EH}}(s;b^2)
&=
\underbrace{
\int_{-1}^{0} S_s(n;b)\,dn
}_{\text{Partial-sum contribution}}
+
\underbrace{
\int_{-1}^{0} T_s(n;b)\,dn
}_{\text{Tail contribution}}
\\
&=
\frac{\sin(\pi s)}{\pi}
\int_0^\infty x^{s-1}
\left[
\frac{\pi[\coth(\pi\beta_b(x))-1]}
{2x\beta_b(x)}
-\frac{1}{2x\beta_b(x)^2}
\right]dx
\\
&\quad+
\int_0^\infty (t^2+b^2)^{-s}\,dt
\\
&=
\frac{\sin(\pi s)}{\pi}
\int_0^\infty x^{s-1}
\left[
\frac{\pi[\coth(\pi\beta_b(x))-1]}
{2x\beta_b(x)}
-\frac{1}{2x\beta_b(x)^2}
\right]dx
\\
&\quad+
\frac{\sqrt{\pi}\,\Gamma(s-\frac12)}
{2\Gamma(s)}b^{1-2s}.
\end{aligned}
\label{eq:epstein-hurwitz-regularization}
\end{equation}

Furthermore, using
\[
    \coth(\pi\beta_b(x))-1
    =\frac{2}{e^{2\pi\beta_b(x)}-1}
\]
and making the substitution
\[
    t=\sqrt{b^2+\frac{1}{x}},
\]
the integral in
\eqref{eq:epstein-hurwitz-regularization}
can be simplified to
\begin{equation}
\begin{aligned}
    \zeta_{\mathrm{EH}}(s;b^2)
    &=
    -\frac{1}{2b^{2s}}
    +\frac{\sqrt{\pi}\,
    \Gamma(s-\frac12)}
    {2\Gamma(s)}b^{1-2s}\\
    &\quad
    +2\sin(\pi s)
    \int_b^\infty
    \frac{(t^2-b^2)^{-s}}
    {e^{2\pi t}-1}\,dt,
\end{aligned}
\label{eq:epstein-hurwitz-simplified}
\end{equation}
where $b>0$ and $0<\operatorname{Re}(s)<1$,
with $s\neq 1/2$. The extension to
$0<\operatorname{Re}(s)\leq 1/2$,
excluding the pole at $s=1/2$,
follows by meromorphic continuation
of the gamma-function term.

Unlike the preceding zeta-type series, the tail
contribution does not vanish in this case.
Instead, integration of the tail over $[-1,0]$
produces an additional term, which is necessary
to recover the Epstein--Hurwitz zeta function.

Thus, the proposed integration procedure can be
applied not only to the analytically extended
partial sums but also to their corresponding tails.

\subsection{Integral Representations of the Barnes Double Zeta Function}
\label{subsec:barnes-double-zeta}

Thus far, we have applied the proposed regularization
scheme primarily to one-dimensional series.
The purpose of this subsection is to investigate
how the same procedure can be extended to
two-dimensional sums, particularly with regard
to the treatment of truncation points and
the cancellation of tail contributions.

As an illustrative example, we consider the
Barnes double zeta function, defined by
\cite{Ruijsenaars2000}
\begin{equation}
    \zeta_2(s,a\mid u,v)
    \coloneqq
    \sum_{j=0}^{\infty}
    \sum_{k=0}^{\infty}
    (a+uj+vk)^{-s},
    \qquad
    \operatorname{Re}(s)>2,
\label{eq:barnes-double-zeta}
\end{equation}
where $a,u,v>0$.
This function admits a meromorphic continuation
to the complex $s$-plane, with a simple pole at $s=2$ and a possible
simple pole at $s=1$.

We first assume $0<u<v$ when describing
the partition. However, since the resulting representations are symmetric
in $u$ and $v$, the assumption on their
relative magnitudes is not essential.

Interchanging the dummy summation indices
when convenient, we write the summand as
$(a+uk+vj)^{-s}$, with $k$ and $j$
corresponding to the horizontal and vertical
directions, respectively.

The partition may be represented schematically by

\[
\left[
\renewcommand{\arraystretch}{1.5}
\begin{array}{ccccccc}
a   &   a+u     & \cdots    & \multicolumn{1}{c|}{un}       & un+u      & un+2u     & \cdots    \\
    &   a+v+u   & \cdots    & \multicolumn{1}{c|}{un}       & un+u      & un+2u     & \cdots    \\
    &   \ddots  & \ddots    & \multicolumn{1}{c|}{\vdots}   & \vdots    & \vdots    & \cdots    \\
    &           &           & \multicolumn{1}{c|}{un}       & un+u      & un+2u     & \cdots    \\
\cline{1-4}\cline{5-7}
\multicolumn{3}{c|}{}
& un+v
& un+v+u
& un+v+2u
& \cdots
\\
\multicolumn{3}{c|}{}
& un+2v
& un+2v+u
& un+2v+2u
& \cdots
\\
\multicolumn{3}{c|}{}
& \vdots
& \vdots
& \vdots
& \ddots
\end{array}
\right]
\]
For convenience, we partition the double sum
into three regions, denoted by $S$, $R$, and $T$.
The upper-left triangular region is denoted by $S$,
the upper-right region by $R$, and the lower-right
region by $T$, as separated by the vertical and
horizontal boundaries in the schematic array.

The partition is schematic. For nonintegral
bounds, the corresponding contributions are
defined through analytically extended geometric
sums rather than literal subsets of the lattice.

The boundary of $S$ is determined
by $a+uk+vj=un$.
The region $R$ lies to the right of this
boundary, while $T$ incorporates the
remaining regions and their corresponding
tail corrections.

We introduce the following notation:
\begin{equation}
\begin{aligned}
    N(n)&\coloneqq\frac{un-a+v}{v},\\
    M(n)&\coloneqq n+1-\frac{a}{v},\\
    D(x)&\coloneqq
    (1-e^{-ux})(1-e^{-vx}),\\
    H(n,x)&\coloneqq
    \frac{e^{-u(n+1)x}}{1-e^{-ux}}.
\end{aligned}
\label{eq:barnes-region-notation}
\end{equation}

The upper endpoint of each row belonging to
$S$ is chosen so that the last term is
associated with the common truncation point $un$.
This convention simplifies the evaluation
of the horizontal tails.

In particular, the terms lying to the
right of $un$ in each row give a contribution
proportional to $u^{-s}\zeta(s,n+1)$.
Although this tail would vanish under the
one-dimensional integration procedure,
its contribution need not vanish when
the sum over the vertical index is
incorporated into the regularization.

\medskip
\noindent\textbf{Case 1: $0<\operatorname{Re}(s)<1$.}

We first evaluate the three contributions
separately. Throughout the following calculations,
finite sums with nonintegral endpoints are understood
through their analytic extensions.

\smallskip
\noindent\textbf{Region $S$.}
For the triangular region, we obtain
\begin{equation}
\begin{aligned}
\mathcal{S}(s)
&\coloneqq
\frac{1}{\Gamma(s)}
\int_0^\infty x^{s-1}
\left[
\int_{-1}^{0}
\sum_{k=0}^{N(n)-1}
\sum_{j=0}^{(un-a-vk)/u}
e^{-(a+uj+vk)x}\,dn
\right]dx\\
&=
\frac{1}{\Gamma(s)}
\int_0^\infty x^{s-1}
\left[
\int_{-1}^{0}
\sum_{k=0}^{N(n)-1}
e^{-(a+vk)x}
\frac{
1-e^{-(un-a-vk+u)x}
}{
1-e^{-ux}
}\,dn
\right]dx\\
&=
\frac{1}{\Gamma(s)}
\int_0^\infty x^{s-1}
\left[
\int_{-1}^{0}
\left(
\frac{e^{-ax}-e^{-(un+v)x}}
{D(x)}
-N(n)H(n,x)
\right)dn
\right]dx\\
&=
\frac{1}{\Gamma(s)}
\int_0^\infty x^{s-1}
F_S^{(1)}(x)\,dx,
\end{aligned}
\label{eq:barnes-region-S-case1}
\end{equation}

where
\begin{equation}
\begin{aligned}
F_S^{(1)}(x)
={}&
\frac{e^{-ax}}{D(x)}
-\frac{e^{-(v-u)x}}
{ux(1-e^{-vx})}\\
&+\frac{1}{vx(e^{ux}-1)}
-\frac{1}{uvx^2}
+\frac{a+u-v}{uvx}.
\end{aligned}
\label{eq:barnes-FS-case1}
\end{equation}

\smallskip
\noindent\textbf{Region $R$.}
The horizontal tail beginning immediately
to the right of the common truncation point
is expressed in terms of the Hurwitz zeta
function as
\begin{equation}
\begin{aligned}
\mathcal{R}(s)
&\coloneqq
\int_{-1}^{0}
\sum_{k=0}^{N(n)-1}
\sum_{j=(un-a-vk)/u+1}^{\infty}
(a+uj+vk)^{-s}\,dn\\
&=
u^{-s}
\int_{-1}^{0}
N(n)\zeta(s,n+1)\,dn\\
&=
\frac{1}{\Gamma(s)}
\int_0^\infty x^{s-1}
\left[
\int_{-1}^{0}
N(n)
\left(
H(n,x)-\frac{1}{ux}
\right)dn
\right]dx\\
&=
\frac{1}{\Gamma(s)}
\int_0^\infty x^{s-1}
F_R^{(1)}(x)\,dx,
\end{aligned}
\label{eq:barnes-region-R-case1}
\end{equation}
where
\begin{equation}
F_R^{(1)}(x)
=
\frac{1}{uvx^2}
-\frac{1}{vx(e^{ux}-1)}
-\frac{1}{2vx}.
\label{eq:barnes-FR-case1}
\end{equation}

Here, the Hurwitz zeta function is represented
through its subtracted Mellin kernel:
\[
u^{-s}\zeta(s,n+1)
=
\frac{1}{\Gamma(s)}
\int_0^\infty x^{s-1}
\left[
H(n,x)-\frac{1}{ux}
\right]dx.
\]

\smallskip
\noindent\textbf{Region $T$.}
We now combine the remaining intermediate
region with its compensating tail contribution.
Using the same convention for the analytically
extended summation limits, we write
\begin{equation}
\begin{aligned}
\mathcal{T}(s)
&\coloneqq
\int_{-1}^{0}
\Bigg[
\sum_{k=N(n)}^{M(n)-1}
\sum_{j=0}^{\infty}
(a+uj+vk)^{-s}\\
&\qquad\qquad
-N(n)u^{-s}\zeta(s,n+1)
\Bigg]dn\\
&=
u^{-s}\int_{-1}^{0}
\Bigg[
\sum_{k=N(n)}^{M(n)-1}
\zeta\left(s,\frac{a+vk}{u}\right)\\
&\qquad\qquad
-N(n)\zeta(s,n+1)
\Bigg]dn.
\end{aligned}
\label{eq:barnes-region-T-hurwitz}
\end{equation}

To evaluate the first term, we use
the Mellin representation of the Hurwitz
zeta function:
\begin{equation}
\begin{aligned}
&u^{-s}
\sum_{k=N(n)}^{M(n)-1}
\zeta\left(s,\frac{a+vk}{u}\right)\\
&\quad=
\frac{1}{\Gamma(s)}
\int_0^\infty x^{s-1}
\Bigg[
\frac{
e^{-(un+v)x}-e^{-v(n+1)x}
}{D(x)}
-\frac{M(n)-N(n)}{ux}
\Bigg]dx\\
&\quad=
\frac{1}{\Gamma(s)}
\int_0^\infty x^{s-1}
\Bigg[
\frac{
e^{-(un+v)x}-e^{-v(n+1)x}
}{D(x)}
-\frac{(v-u)n}{uvx}
\Bigg]dx.
\end{aligned}
\label{eq:barnes-T-hurwitz-expansion}
\end{equation}

Substituting this expression into
\eqref{eq:barnes-region-T-hurwitz},
we obtain
\begin{equation}
\begin{aligned}
\mathcal{T}(s)
&=
\frac{1}{\Gamma(s)}
\int_0^\infty x^{s-1}
\Bigg[
\int_{-1}^{0}
\Bigg(
\frac{
e^{-(un+v)x}-e^{-v(n+1)x}
}{D(x)}\\
&\qquad
-\frac{(v-u)n}{uvx}
-N(n)
\left[
H(n,x)-\frac{1}{ux}
\right]
\Bigg)dn
\Bigg]dx\\
&=
\frac{1}{\Gamma(s)}
\int_0^\infty x^{s-1}
F_T^{(1)}(x)\,dx,
\end{aligned}
\label{eq:barnes-region-T-case1}
\end{equation}
where
\begin{equation}
\begin{aligned}
F_T^{(1)}(x)
={}&
\frac{e^{-(v-u)x}}
{ux(1-e^{-vx})}
-\frac{1}{uvx^2}\\
&+\frac{v-2u}{2uvx}.
\end{aligned}
\label{eq:barnes-FT-case1}
\end{equation}

For later comparison, the contributions
from $R$ and $T$ can also be written as
\[
\begin{aligned}
\mathcal{R}(s)
&=
\frac{u^{1-s}}{v(1-s)}
\zeta(s-1),\\
\mathcal{T}(s)
&=
\frac{v^{1-s}}{u(s-1)}
\zeta\left(s-1,1-\frac{u}{v}\right).
\end{aligned}
\]

In particular, these expressions follow
from the Mellin representation
\[
\begin{aligned}
\zeta(s-1,q)
&=
\frac{1}{\Gamma(s-1)}
\int_0^\infty t^{s-2}
\Bigg[
\frac{e^{-qt}}{1-e^{-t}}\\
&\qquad
-\frac{1}{t}
-\left(\frac12-q\right)
\Bigg]dt,
\end{aligned}
\]
where $q>0$ and $0<\operatorname{Re}(s)<1$.

Finally, combining the three regions gives
\begin{equation}
\begin{aligned}
\zeta_2(s,a\mid u,v)
&=
\mathcal{S}(s)+\mathcal{R}(s)+\mathcal{T}(s)\\
&=
\frac{1}{\Gamma(s)}
\int_0^\infty x^{s-1}
\Big[
F_S^{(1)}(x)
+F_R^{(1)}(x)
+F_T^{(1)}(x)
\Big]dx\\
&=
\frac{1}{\Gamma(s)}
\int_0^\infty x^{s-1}
\Bigg[
\frac{e^{-ax}}
{(1-e^{-ux})(1-e^{-vx})}\\
&\qquad
-\frac{1}{uvx^2}
-\frac{u+v-2a}{2uvx}
\Bigg]dx,
\end{aligned}
\label{eq:barnes-double-zeta-case1}
\end{equation}
for $a,u,v>0$ and
$0<\operatorname{Re}(s)<1$.

\medskip
\noindent\textbf{Case 2: $1<\operatorname{Re}(s)<2$.}

We now consider the strip
$1<\operatorname{Re}(s)<2$.
The geometric decomposition and the calculation
of the finite partial sums remain unchanged.
However, the Mellin representations of the
Hurwitz zeta functions differ from those
used in Case 1.

In particular, we retain the original
Mellin kernel of $S$ and combine it with
the contribution from $R$ before evaluating
the resulting integral.

\smallskip
\noindent\textbf{Region $S$.}
As in Case 1, we first evaluate the inner
geometric sum and then analytically extend
the outer finite sum.
At the level of the Mellin kernels, we have
\begin{equation}
\begin{aligned}
\mathcal{S}(s)
&\overset{\mathrm{formal}}{=}
\frac{1}{\Gamma(s)}
\int_0^\infty x^{s-1}
\left[
\int_{-1}^{0}
\sum_{k=0}^{N(n)-1}
\sum_{j=0}^{(un-a-vk)/u}
e^{-(a+uj+vk)x}\,dn
\right]dx\\
&=
\frac{1}{\Gamma(s)}
\int_0^\infty x^{s-1}
\left[
\int_{-1}^{0}
\sum_{k=0}^{N(n)-1}
e^{-(a+vk)x}
\frac{
1-e^{-(un-a-vk+u)x}
}{
1-e^{-ux}
}\,dn
\right]dx\\
&=
\frac{1}{\Gamma(s)}
\int_0^\infty x^{s-1}
\left[
\int_{-1}^{0}
\left(
\frac{e^{-ax}-e^{-(un+v)x}}
{D(x)}
-N(n)H(n,x)
\right)dn
\right]dx\\
&\overset{\mathrm{formal}}{=}
\frac{1}{\Gamma(s)}
\int_0^\infty x^{s-1}
F_S^{(1)}(x)\,dx,
\end{aligned}
\label{eq:barnes-region-S-case2}
\end{equation}
where $F_S^{(1)}(x)$ is exactly the
same kernel as in
\eqref{eq:barnes-FS-case1}.
No additional subtraction is introduced
at this stage.

\smallskip
\noindent\textbf{Region $R$.}
For $\operatorname{Re}(s)>1$, the Hurwitz
zeta function has the Mellin representation
\[
u^{-s}\zeta(s,n+1)
=
\frac{1}{\Gamma(s)}
\int_0^\infty x^{s-1}
H(n,x)\,dx,
\qquad n>-1.
\]

In contrast to Case 1, the subtraction term
$1/(ux)$ is no longer required.
Consequently, the corresponding
contribution from $R$ is formally
expressed as
\begin{equation}
\begin{aligned}
\mathcal{R}(s)
&\overset{\mathrm{formal}}{=}
\int_{-1}^{0}
\sum_{k=0}^{N(n)-1}
\sum_{j=(un-a-vk)/u+1}^{\infty}
(a+uj+vk)^{-s}\,dn\\
&=
u^{-s}\int_{-1}^{0}
N(n)\zeta(s,n+1)\,dn\\
&\overset{\mathrm{formal}}{=}
\frac{1}{\Gamma(s)}
\int_0^\infty x^{s-1}
\left[
\int_{-1}^{0}
N(n)H(n,x)\,dn
\right]dx\\
&\overset{\mathrm{formal}}{=}
\frac{1}{\Gamma(s)}
\int_0^\infty x^{s-1}
F_R^{(2)}(x)\,dx,
\end{aligned}
\label{eq:barnes-region-R-case2}
\end{equation}
where
\begin{equation}
\begin{aligned}
F_R^{(2)}(x)
&=
F_R^{(1)}(x)
+\frac{1}{ux}
\int_{-1}^{0}N(n)\,dn\\
&=
F_R^{(1)}(x)
+\frac{v-a-u/2}{uvx}\\
&=
\frac{v-a-u}{uvx}
+\frac{1}{uvx^2}
-\frac{1}{vx(e^{ux}-1)}.
\end{aligned}
\label{eq:barnes-FR-case2}
\end{equation}

Although the individual Mellin integrals
associated with $S$ and $R$ need not
converge in the present strip,
their combined kernel simplifies to
\begin{equation}
\begin{aligned}
&F_S^{(1)}(x)+F_R^{(2)}(x)\\
&\quad=
\frac{e^{-ax}}{D(x)}
-\frac{e^{-(v-u)x}}
{ux(1-e^{-vx})}.
\end{aligned}
\label{eq:barnes-SR-case2-kernel}
\end{equation}

Therefore, combining the two regions
before performing the Mellin integration
gives the convergent representation
\begin{equation}
\begin{aligned}
\mathcal{S}(s)+\mathcal{R}(s)
&=
\frac{1}{\Gamma(s)}
\int_0^\infty x^{s-1}
\Bigg[
\frac{e^{-ax}}
{(1-e^{-ux})(1-e^{-vx})}\\
&\qquad\qquad
-\frac{e^{-(v-u)x}}
{ux(1-e^{-vx})}
\Bigg]dx.
\end{aligned}
\label{eq:barnes-SR-case2}
\end{equation}

\smallskip
\noindent\textbf{Region $T$.}
The Hurwitz zeta representation obtained
in Case 1 remains unchanged:
\begin{equation}
\begin{aligned}
\mathcal{T}(s)
&=
\frac{v^{1-s}}{u(s-1)}
\zeta\left(s-1,1-\frac{u}{v}\right)\\
&=
\frac{v^{1-s}}
{u(s-1)\Gamma(s-1)}
\int_0^\infty t^{s-2}
\left[
\frac{e^{-(1-u/v)t}}{1-e^{-t}}
-\frac{1}{t}
\right]dt\\
&=
\frac{1}{\Gamma(s)}
\int_0^\infty x^{s-1}
F_T^{(2)}(x)\,dx,
\end{aligned}
\label{eq:barnes-region-T-case2}
\end{equation}
where
\begin{equation}
F_T^{(2)}(x)
=
\frac{e^{-(v-u)x}}
{ux(1-e^{-vx})}
-\frac{1}{uvx^2}.
\label{eq:barnes-FT-case2}
\end{equation}

Here, the Mellin representation of
$\zeta(s-1,q)$ requires only the
subtraction of $1/t$, whereas the additional constant subtraction used in Case 1
is no longer necessary, owing to the different Mellin
integral representations of the Hurwitz zeta function
in the respective ranges of $\operatorname{Re}(s-1)$.

Finally, combining the contributions
from all three regions, we obtain
\begin{equation}
\begin{aligned}
\zeta_2(s,a\mid u,v)
&=
\mathcal{S}(s)+\mathcal{R}(s)+\mathcal{T}(s)\\
&=
\frac{1}{\Gamma(s)}
\int_0^\infty x^{s-1}
\Big[
F_S^{(1)}(x)
+F_R^{(2)}(x)
+F_T^{(2)}(x)
\Big]dx\\
&=
\frac{1}{\Gamma(s)}
\int_0^\infty x^{s-1}
\Bigg[
\frac{e^{-ax}}
{(1-e^{-ux})(1-e^{-vx})}
-\frac{1}{uvx^2}
\Bigg]dx,
\end{aligned}
\label{eq:barnes-double-zeta-case2}
\end{equation}
for $a,u,v>0$ and
$1<\operatorname{Re}(s)<2$.

\begin{remark}
Alternatively, the contribution from $T$ can be
evaluated directly by using the integral properties
of the Barnes double zeta function. Indeed,
\begin{equation}
\begin{aligned}
\mathcal{T}(s)
&=\int_{-1}^{0}
\zeta_2(s,un+v\mid u,v)\,dn\\
&=\frac{
\zeta_2(s-1,v\mid u,v)
-\zeta_2(s-1,v-u\mid u,v)
}{u(1-s)}\\
&=\frac{v^{1-s}}{u(s-1)}
\zeta\left(s-1,1-\frac{u}{v}\right).
\end{aligned}
\label{eq:barnes-T-alternative}
\end{equation}
Here, we have used the differentiation and
shift relations of the Barnes double zeta function.
By meromorphic continuation, this identity
holds in both $0<\operatorname{Re}(s)<1$
and $1<\operatorname{Re}(s)<2$.
\end{remark}

The remaining tail contribution is given by
the integral of $\zeta_2(s,un+v\mid u,v)$
over $n\in[-1,0]$.
As shown in \eqref{eq:barnes-T-alternative}, this contribution
coincides with $T(s)$, thereby justifying
the decomposition into $S$, $R$, and $T$.

\subsection{Regularization of Other Divergent Series}
\label{subsec:other-divergent-series}

Thus far, we have primarily investigated the
regularization of divergent series associated
with zeta functions and their generalizations.
In this subsection, we briefly examine whether
the proposed regularization scheme can also
be applied to other divergent series that are
not explicitly expressed in terms of zeta functions.

\subsubsection{Power Functions}
\label{subsubsec:power-functions}

In Subsection~\ref{subsec:power-sums}, we expressed
the finite sums of positive integer powers
$\sum_{k=1}^{n}k^a$, where $a$ is a positive
integer, in terms of Bernoulli polynomials
using Faulhaber's formula. We then showed
that applying the proposed regularization
scheme yields $\zeta(-a)$.

Although the Bernoulli polynomials arose
from finite power sums, the proposed
regularization scheme can also be applied
directly to the power function $x^a$,
without initially expressing it as a partial sum.
For positive integers $a$, we obtain
\begin{equation}
\begin{aligned}
\operatorname*{Reg\,lim}_{x\to\infty}x^a
&\coloneqq \int_{-1}^{0}x^a\,dx\\
&=\frac{(-1)^a}{a+1}.
\end{aligned}
\label{eq:power-function-regularization}
\end{equation}

\begin{remark}
The power function $n^a$ can also be
represented as a finite sum of unit terms:
\[
    n^a=\sum_{k=1}^{n^a}1,
    \qquad n\in\mathbb{N}.
\]
Thus, the same result can be obtained
by analytically extending this finite sum
with respect to $n$ and applying the
proposed regularization scheme.
\end{remark}

\subsubsection{Divergent Geometric Series}
\label{subsubsec:divergent-geometric-series}

Consider the geometric series with first term
$a$ and common ratio $r>1$.
Using the decomposition in \eqref{eq:split-series},
we formally write
\begin{equation}
\begin{aligned}
S
&\coloneqq a\sum_{k=0}^{\infty}r^k\\
&=a\sum_{k=0}^{n}r^k
+a\sum_{k=n+1}^{\infty}r^k\\
&=a\frac{1-r^{n+1}}{1-r}
+ar^{n+1}\sum_{k=0}^{\infty}r^k\\
&=a\frac{1-r^{n+1}}{1-r}
+r^{n+1}S.
\end{aligned}
\label{eq:divergent-geometric-series}
\end{equation}

Solving for $S$, we obtain
\begin{equation}
    S=\frac{a}{1-r}.
\label{eq:geometric-regularization}
\end{equation}

Notably, the dependence on the truncation
parameter $n$ disappears before integration
over $[-1,0]$ is performed.
Thus, the proposed integration procedure
recovers the analytically continued value
of the geometric series.

Alternatively, the result can be obtained by
using the symmetry relation \eqref{eq:symmetry}, which corresponds
to replacing $n$ by $-n-1$ before taking the limit as $n\to\infty$.

\subsubsection{Recovering a Result of Aghili and Tafazoli}
\label{subsubsec:aghili-tafazoli}

We now show that a result obtained by
Aghili and Tafazoli \cite{AghiliTafazoli2018}
can be recovered directly using the proposed
regularization scheme.

We first express the divergent integral
as a sum over successive unit intervals:
\begin{equation}
    \int_0^\infty x^r\,dx
    =
    \sum_{k=1}^{\infty}
    \int_{k-1}^{k}x^r\,dx.
\label{eq:divergent-power-integral}
\end{equation}

The corresponding finite partial sum is
\begin{equation}
\begin{aligned}
    S(n)
    &\coloneqq
    \sum_{k=1}^{n}
    \int_{k-1}^{k}x^r\,dx\\
    &=\int_0^n x^r\,dx\\
    &=\frac{n^{r+1}}{r+1}.
\end{aligned}
\label{eq:divergent-power-partial-sum}
\end{equation}

Applying the proposed regularization scheme,
we obtain, for nonnegative integers $r$,
\begin{equation}
\begin{aligned}
    \int_{-1}^{0}S(n)\,dn
    &=\frac{1}{r+1}
    \int_{-1}^{0}n^{r+1}\,dn\\
    &=\frac{(-1)^{r+1}}
    {(r+1)(r+2)}.
\end{aligned}
\label{eq:divergent-power-regularization}
\end{equation}

This agrees with the regularized value
obtained by Aghili and Tafazoli
\cite{AghiliTafazoli2018},
without requiring the intermediate
expansion in terms of Bernoulli numbers.

\subsubsection{The Logarithmic Series and Raabe's Integral}
\label{subsubsec:raabe-integral}

Consider the divergent series
\[
    \log 1+\log 2+\log 3+\cdots.
\]
Its finite partial sum is given by
\begin{equation}
    \sum_{k=1}^{n}\log k
    =\log\Gamma(n+1).
\label{eq:logarithmic-partial-sum}
\end{equation}

Applying the proposed regularization scheme,
we obtain
\begin{equation}
\begin{aligned}
    \int_{-1}^{0}
    \sum_{k=1}^{n}\log k\,dn
    &=\int_{-1}^{0}\log\Gamma(n+1)\,dn\\
    &=\int_0^1\log\Gamma(t)\,dt\\
    &=\frac12\log(2\pi).
\end{aligned}
\label{eq:logarithmic-regularization}
\end{equation}

This result coincides with the value obtained
by zeta regularization,
\[
    -\zeta'(0)=\frac12\log(2\pi),
\]
while the integral appearing in
\eqref{eq:logarithmic-regularization}
is the classical Raabe integral
\cite{Spreafico2013,Amdeberhan2011}.

However, a different situation arises when
the logarithm is omitted and the corresponding
infinite product is considered directly.
For positive integers $n$, we have
\[
    \prod_{k=1}^{n}k=\Gamma(n+1).
\]
In this case, direct application of the
proposed integration procedure gives
\[
    \int_{-1}^{0}\Gamma(n+1)\,dn
    =\int_0^1\Gamma(t)\,dt,
\]
which diverges due to the singularity
of the gamma function at $t=0$.

On the other hand, as in the treatment of
the Euler--Mascheroni constant in the proof of
Corollary~\ref{cor:euler-mascheroni},
we may choose $n+1$ instead of $n$
as the truncation point. Since
\[
    \prod_{k=1}^{n+1}k=\Gamma(n+2),
\]
the corresponding integral becomes
\begin{equation}
\begin{aligned}
    \int_{-1}^{0}\Gamma(n+2)\,dn
    &=\int_1^2\Gamma(t)\,dt\\
    &=\int_0^\infty
    \frac{e^{-x}(x-1)}{\log x}\,dx\\
    &\approx 0.922745950681.
\end{aligned}
\label{eq:factorial-product-regularization}
\end{equation}

This example illustrates the dependence
of the proposed procedure on the choice
of truncation point and the exact
analytic expression for the finite
partial sums or products.

In particular, applying the proposed
regularization scheme to the logarithm
of an infinite product and subsequently
exponentiating the result does not, in
general, reproduce the value obtained
by applying the integration procedure
directly to the corresponding product.
Thus, the proposed regularization scheme
does not automatically preserve nonlinear
operations such as exponentiation.

For more general divergent series not
directly associated with zeta functions,
further investigation is required to
identify suitable truncation points and
determine whether the corresponding
tail contributions vanish or must
be retained. A systematic extension
of the proposed regularization scheme
to such series is therefore left
for future work.

\section{Convergent Series}
\label{sec:convergent-series}

\subsection{Convergent Geometric Series}
\label{subsubsec:convergent-geometric-series}

Let \(S(N)=\sum_{k=0}^{N}ar^k\) be a geometric partial sum. For
\(|r|<1\), adding the tail \(T(N)=\sum_{k=N+1}^{\infty}ar^k\) gives
\begin{equation}
    \sum_{k=0}^{\infty}ar^k
    = \underbrace{\frac{a(1-r^{N+1})}{1-r}}_{S(N)}
      + \underbrace{\frac{ar^{N+1}}{1-r}}_{T(N)}
    = \frac{a}{1-r}.
    \label{eq:convergent-geometric-tail}
\end{equation}
As \(N\to\infty\), the factor \(r^{N+1}\) tends to zero, so the tail
vanishes and \(S(N)\to a/(1-r)\).

For \(|r|>1\), applying the reflection \(n\mapsto -n-1\) used in
\eqref{eq:zeta-negative-cutoff} to the closed form of \(S(n)\) gives a partial sum
in descending powers of \(r\),
\begin{equation}
    S(-N-1)
    = \frac{a(1-r^{-N})}{1-r}
    = -a\sum_{k=1}^{N}r^{-k}.
    \label{eq:convergent-geometric-reflection}
\end{equation}
As in Section~\ref{subsubsec:divergent-geometric-series}, we obtain
\begin{equation}
    \frac{a}{1-r}
    =
    \begin{cases}
        \displaystyle\lim_{N\to\infty}S(N),     & |r|<1,\\[6pt]
        \displaystyle\lim_{N\to\infty}S(-N-1),  & |r|>1.
    \end{cases}
    \label{eq:convergent-geometric-limits}
\end{equation}

\begin{remark}
When both cutoff limits diverge and the averaged tail vanishes, our
scheme averages the extended partial sum over \(-1<n<0\).
In \eqref{eq:convergent-geometric-limits}, we first take the limit in
the convergent direction. The subsequent average integrates the constant
\(a/(1-r)\) over an interval of length one. The order matters even for
\(0<r<1\), where a direct average gives
\(\int_{-1}^{0}S(n)\,dn=a/(1-r)+a/\log r\).
For $|r|=1$, $r\ne1$, and $a\ne0$,
neither cutoff limit converges.
In this case, Abel summation provides the value
$\lim_{\rho\uparrow1}a/(1-\rho r)=a/(1-r)$,
rather than the integral regularization
defined above.
\end{remark}

\subsection{Polylogarithm and Lerch transcendent}
\label{subsubsec:polylogarithm-and-lerch-transcendent}

For the polylogarithm, we begin with \(|z|<1\) and \(\Re(s)>0\).
The Mellin representation of \(k^{-s}\) gives
\begin{equation}
    \operatorname{Li}_s(z)
    = \sum_{k=1}^{\infty}\frac{z^k}{k^s}
    = \frac{1}{\Gamma(s)}
      \int_0^\infty x^{s-1}\sum_{k=1}^{\infty}(ze^{-x})^k\,dx.
    \label{eq:polylog-geometric-series}
\end{equation}
At each \(x>0\), both the first term and the common ratio are
\(r=ze^{-x}\). Wherever \(|r|\ne1\), we set \(a=r\) in
\eqref{eq:convergent-geometric-limits} and take the limit in the
convergent direction before integrating in \(x\).
The two directions yield the same kernel,
\begin{equation}
    \sum_{k=1}^{\infty}r^k=\frac{r}{1-r}\quad (|r|<1),
    \qquad
    -\sum_{k=0}^{\infty}r^{-k}=\frac{r}{1-r}\quad (|r|>1).
    \label{eq:polylog-geometric-directions}
\end{equation}
We call the series in powers of \(r\) with partial sums \(S(N)\) the
\emph{forward expansion}. Applying the cutoff reflection \(N\mapsto -N-1\)
before taking the limit gives the \emph{reflected expansion}, a series
in powers of \(r^{-1}\) with partial sums \(S(-N-1)\).
Since \(|r|=|z|e^{-x}\), the forward expansion converges for every
\(x>0\) when \(|z|\le1\). For \(|z|>1\), the reflected expansion converges
on \(0<x<\log|z|\) and the forward expansion on \(x>\log|z|\).
The common kernel is continuous at \(x=\log|z|\) whenever
\(z\notin[1,\infty)\).

The resulting integral is holomorphic in \(z\) off the cut
\([1,\infty)\) and agrees with the defining series for \(|z|<1\).
It therefore gives the analytic continuation
\begin{equation}
    \operatorname{Li}_s(z)
    = \frac{1}{\Gamma(s)}
      \int_0^\infty x^{s-1}\frac{ze^{-x}}{1-ze^{-x}}\,dx,
    \qquad \Re(s)>0,\quad z\notin[1,\infty).
    \label{eq:polylog-convergent-mellin}
\end{equation}
For \(z\ne0\), the kernel can also be written as \(1/(e^x/z-1)\).
At \(z=1\), the integral converges for \(\Re(s)>1\). For real \(z>1\),
the kernel has a simple pole at \(x=\log z\).

The same argument applies to the Lerch transcendent
$\Phi(z,s,\alpha)$, with kernel
$e^{-\alpha x}/(1-ze^{-x})$, for
$\Re(\alpha)>0$, $\Re(s)>0$,
and $z\notin[1,\infty)$.
At $z=1$, the integral converges for $\Re(s)>1$.

\section{Alternating Series}
\label{sec:alternating-series}

In this section, we extend our regularization scheme to alternating 
series. As demonstrated in the preceding sections, our approach 
may proceed by finding an appropriate cutoff $f(n)$ for which
the integral of the tail vanishes, thereby evaluating
\begin{equation}
\label{eq:regularized-partial-sum}
    \int_{-1}^{0} S(f(n))\,dn.
\end{equation}

For alternating series, however, it may be more difficult than for
the zeta-type series considered previously to find a cutoff that
directly eliminates the contribution of the tail. We therefore separate the series into its positive
and negative subseries and apply our regularization
scheme using appropriately related cutoffs, so that
the tail contributions can be combined and, in
certain cases, cancel.

\begin{proposition}
\label{prop:regularization-of-alternating-series}
Let
\begin{equation}
\label{eq:alternating-series-definition}
    S \coloneqq a_1-b_1+a_2-b_2+a_3-b_3+\cdots
\end{equation}
be a conditionally convergent alternating series, where
$a_k,b_k>0$. Write formally
\begin{equation}
\label{eq:positive-and-negative-subseries}
    A \coloneqq \sum_{k=1}^{\infty}a_k,
    \qquad
    B \coloneqq \sum_{k=1}^{\infty}b_k,
\end{equation}
so that both $A$ and $B$ are divergent.

Let $f(n)$ and $g(n)$ be the respective cutoffs associated
with the positive and negative subseries, and define
\begin{equation}
\label{eq:positive-and-negative-partial-sums}
    A(f(n)) \coloneqq \sum_{k=1}^{f(n)}a_k,
    \qquad
    B(g(n)) \coloneqq \sum_{k=1}^{g(n)}b_k,
\end{equation}
where the partial sums are continuously extended with
respect to their last terms.

The cutoffs of the individual subseries must be chosen
consistently with a common cutoff variable and must
reflect the relative arrangement of the positive and
negative terms in the entire series.

Suppose that the combined partial sum admits an integral
representation of the form
\begin{equation}
\label{eq:alternating-series-combined-kernel}
    P(n)
    \coloneqq A(f(n))-B(g(n))
    =
    \int_{0}^{\infty}K(n,x)\,dx.
\end{equation}
If $P(n)$ is independent of $n$ throughout an admissible
range extending to infinity, and
\[
    \lim_{n\to\infty}P(n)=S,
\]
then, for any continuous choice of the common cutoff
variable $h(n)$ within this range, we have
\begin{equation}
\label{eq:alternating-series-general-regularization}
    S
    =
    \int_{-1}^{0}
    \left(
        \int_{0}^{\infty}K(h(n),x)\,dx
    \right)\,dn,
\end{equation}
provided that the inner integral exists.

In accordance with our regularization scheme, the
integration with respect to the common cutoff variable
$n$ is performed last.
\end{proposition}

An important distinction must be made between the choice
of the common cutoff variable and the relationship
between the cutoffs $f(n)$ and $g(n)$.
While the former may be varied within the admissible range
without affecting the resulting value under the conditions
of Proposition~\ref{prop:regularization-of-alternating-series},
the latter must reflect the relative arrangement of the
positive and negative terms in the entire series $S$.

This observation is closely related to the Riemann rearrangement
theorem, according to which the sum of a conditionally convergent
series may change under a rearrangement of its terms.
In the framework of our regularization scheme, such a
rearrangement may alter the relationship between the individual
cutoffs, thereby modifying the continuously extended partial-sum
expression and hence its integral over $(-1,0)$.

We first illustrate this approach by considering the alternating
harmonic series.

\subsection{Conditionally Convergent Alternating Series}
\label{subsec:conditionally-convergent-alternating-series}

\subsubsection{The Alternating Harmonic Series}
\label{subsubsec:alternating-harmonic-series}

Consider the well-known alternating harmonic series
\begin{equation}
\label{eq:alternating-harmonic-series}
    S=\log 2
    =1-\frac{1}{2}+\frac{1}{3}-\frac{1}{4}
    +\frac{1}{5}-\frac{1}{6}+\cdots.
\end{equation}

Separating the series into its positive and negative subseries,
we observe that the positive terms occupy positions $2k-1$,
whereas the negative terms occupy positions $2k$
in the original series.

Since each subseries is of zeta type with a spacing of $2$,
we use a common cutoff $n$ for the denominators, following the
cutoff approach in Subsection~\ref{subsec:zeta-functions}.
The last terms of the two partial sums are determined by
\begin{equation}
\label{eq:alternating-harmonic-cutoff-equations}
    2k-1=n,
    \qquad
    2k=n,
\end{equation}
which yield
\begin{equation}
\label{eq:alternating-harmonic-summation-limits}
    k=\frac{n+1}{2},
    \qquad
    k=\frac{n}{2},
\end{equation}
respectively. Thus, applying our regularization scheme, we obtain
\begin{equation}
\label{eq:alternating-harmonic-regularization}
    S=
    \int_{-1}^{0}
    \left(
        \sum_{k=1}^{\frac{n+1}{2}}\frac{1}{2k-1}
        -
        \sum_{k=1}^{\frac{n}{2}}\frac{1}{2k}
    \right)\,dn.
\end{equation}

Using the exponential kernel $e^{-x}$, we have
\begin{align}
    S
    &=
    \int_{0}^{\infty}\int_{-1}^{0}
    \left(
        \frac{e^{-x}
        \left(1-e^{-2x\frac{n+1}{2}}\right)}
        {1-e^{-2x}}
        -
        \frac{e^{-2x}
        \left(1-e^{-2x\frac{n}{2}}\right)}
        {1-e^{-2x}}
    \right)\,dn\,dx \notag \\
    &=
    \int_{0}^{\infty}\int_{-1}^{0}
    \frac{e^{-x}-e^{-2x}}{1-e^{-2x}}
    \,dn\,dx \notag \\
    &=
    \int_{0}^{\infty}\frac{1}{e^x+1}\,dx \notag \\
    &=\log 2.
\label{eq:alternating-harmonic-kernel-evaluation}
\end{align}

In this example, the two tail contributions, and hence all
terms involving $n$, cancel before the integration with
respect to $n$. This is consistent with the principle in
Proposition~\ref{prop:regularization-of-alternating-series}.

From the standpoint of ordinary convergence, this result
is also natural: although the series is only conditionally
convergent, its sum is independent of the choice of cutoffs
that preserve the original ordering and tend to infinity.

\subsubsection{Simple Rearrangements of the Alternating Harmonic Series}
\label{subsubsec:simple-rearrangements-of-the-alternating-harmonic-series}

Following the notion of simple rearrangements discussed by
Cowen et al.~\cite{Cowen1980} and Dence~\cite{Dence2008},
we consider rearrangements of the alternating harmonic series
in which the relative order within each of the positive and
negative subseries is preserved.

For positive integers $p$ and $q$, we denote by $S_{p,q}$
the sum of the rearranged series consisting of successive
blocks of $p$ positive terms followed by $q$ negative terms.
In particular, $S_{1,1}$ corresponds to the original
alternating harmonic series.

For example, the $(3,2)$-rearrangement is given by
\begin{align}
    S_{3,2}
    &=
    \underbrace{\left(1+\frac{1}{3}+\frac{1}{5}\right)}
    _{3\text{ positive terms}}
    -
    \underbrace{\left(\frac{1}{2}+\frac{1}{4}\right)}
    _{2\text{ negative terms}} \notag \\
    &\quad+
    \left(\frac{1}{7}+\frac{1}{9}+\frac{1}{11}\right)
    -
    \left(\frac{1}{6}+\frac{1}{8}\right)
    +\cdots.
\label{eq:three-two-rearrangement}
\end{align}

It is known that the sum of such a rearrangement is given by
\begin{equation}
\label{eq:sum-of-simple-rearrangements}
    S_{p,q}
    =
    \log 2+\frac{1}{2}\log\frac{p}{q}
    =
    \log\left(2\sqrt{\frac{p}{q}}\right).
\end{equation}

We now show that the same result can be recovered by applying
our regularization scheme with appropriate cutoffs reflecting
the arrangement of the positive and negative terms.
As discussed in
Proposition~\ref{prop:regularization-of-alternating-series},
we introduce a common cutoff parameter $n$.
For a rearrangement consisting of $p$ positive terms followed
by $q$ negative terms, we choose the respective cutoffs
$pn$ and $qn$, so that the combined contribution of the
last terms of the continuously extended subseries vanishes:
\begin{equation}
\label{eq:last-term-cancellation}
    \frac{p}{pn}-\frac{q}{qn}=0.
\end{equation}

The initial denominators of the $p$ positive subseries are
given by
\begin{equation}
\label{eq:positive-initial-denominators}
    \{2u-1:1\leq u\leq p\},
\end{equation}
whereas those of the $q$ negative subseries are given by
\begin{equation}
\label{eq:negative-initial-denominators}
    \{2v:1\leq v\leq q\}.
\end{equation}

The spacings of the positive and negative subseries are
$2p$ and $2q$, respectively. Since their last terms are
chosen to be $1/(pn)$ and $1/(qn)$, the continuously
extended term counts are given by
\begin{equation}
\label{eq:rearranged-subseries-term-counts}
    \frac{pn-(2u-1)+2p}{2p},
    \qquad
    \frac{qn-2v+2q}{2q},
\end{equation}
respectively.

Using the exponential kernel $e^{-x}$, we express the
continuously extended partial sums as
\begin{align}
    K_{p,q}(n,x)
    &\coloneqq
    \sum_{u=1}^{p}
    \sum_{k=0}^{\frac{pn-(2u-1)}{2p}}
    e^{-(2u-1)x}e^{-2pkx} \notag \\
    &\quad-
    \sum_{v=1}^{q}
    \sum_{k=0}^{\frac{qn-2v}{2q}}
    e^{-2vx}e^{-2qkx} \notag \\
    &=
    \sum_{u=1}^{p}
    \frac{
        e^{-(2u-1)x}
        \left(
            1-e^{-2px\frac{pn-(2u-1)+2p}{2p}}
        \right)
    }{1-e^{-2px}} \notag \\
    &\quad-
    \sum_{v=1}^{q}
    \frac{
        e^{-2vx}
        \left(
            1-e^{-2qx\frac{qn-2v+2q}{2q}}
        \right)
    }{1-e^{-2qx}}.
\label{eq:rearranged-partial-sum-kernel}
\end{align}

The corresponding regularized expression is
\begin{equation}
\label{eq:rearrangement-regularization-n-first}
    S_{p,q}
    =
    \int_{0}^{\infty}\int_{-1}^{0}
    K_{p,q}(n,x)\,dn\,dx.
\end{equation}

In contrast to the preceding example, the terms involving $n$
do not cancel identically when $p\neq q$. Nevertheless,
as we shall show below, the resulting expression becomes
independent of $n$ upon integration with respect to $x$.

In accordance with our regularization scheme, we perform
the integration with respect to $n$ last. Thus,
\begin{equation}
\label{eq:rearrangement-regularization-x-first}
    S_{p,q}
    =
    \int_{-1}^{0}
    \left(
        \int_{0}^{\infty}K_{p,q}(n,x)\,dx
    \right)\,dn.
\end{equation}

By simplifying the geometric sums, we obtain
\begin{align}
    K_{p,q}(n,x)
    &=
    \frac{1}{e^x+1}
    -
    \frac{p e^{-p(n+2)x}}{1-e^{-2px}}
    +
    \frac{q e^{-q(n+2)x}}{1-e^{-2qx}}.
\label{eq:rearranged-kernel-simplified}
\end{align}

For a fixed $n\in(-1,0)$, let
\begin{equation}
\label{eq:rearrangement-auxiliary-kernel}
    h_n(t)\coloneqq
    \frac{e^{-(n+2)t}}{1-e^{-2t}}.
\end{equation}
Since the last two terms of $K_{p,q}(n,x)$ are not
individually integrable over $(0,\infty)$, we evaluate
their combined contribution by introducing a common
lower limit $\varepsilon>0$. Making the substitutions
$t=qx$ and $t=px$, respectively, we obtain
\begin{align}
    &\int_{0}^{\infty}
    \left(
        \frac{q e^{-q(n+2)x}}{1-e^{-2qx}}
        -
        \frac{p e^{-p(n+2)x}}{1-e^{-2px}}
    \right)\,dx \notag \\
    &\quad=
    \lim_{\varepsilon\to0^+}
    \left(
        \int_{q\varepsilon}^{\infty}h_n(t)\,dt
        -
        \int_{p\varepsilon}^{\infty}h_n(t)\,dt
    \right) \notag \\
    &\quad=
    \lim_{\varepsilon\to0^+}
    \int_{q\varepsilon}^{p\varepsilon}h_n(t)\,dt.
\label{eq:rearrangement-tail-integral}
\end{align}

Noting that
\begin{equation}
\label{eq:rearrangement-auxiliary-kernel-asymptotic}
    h_n(t)=\frac{1}{2t}+O(1)
    \qquad (t\to0^+),
\end{equation}
we find
\begin{align}
    \lim_{\varepsilon\to0^+}
    \int_{q\varepsilon}^{p\varepsilon}h_n(t)\,dt
    &=
    \lim_{\varepsilon\to0^+}
    \int_{q\varepsilon}^{p\varepsilon}\frac{1}{2t}\,dt \notag \\
    &=
    \frac{1}{2}\log\frac{p}{q}.
\label{eq:rearrangement-tail-integral-evaluation}
\end{align}

Consequently,
\begin{equation}
\label{eq:rearrangement-integrated-kernel}
    \int_{0}^{\infty}K_{p,q}(n,x)\,dx
    =
    \log 2+\frac{1}{2}\log\frac{p}{q},
\end{equation}
which is independent of $n$.

Finally, performing the integration with respect to $n$,
we obtain
\begin{align}
    S_{p,q}
    &=
    \int_{-1}^{0}
    \left(
        \log 2+\frac{1}{2}\log\frac{p}{q}
    \right)\,dn \notag \\
    &=
    \log 2+\frac{1}{2}\log\frac{p}{q},
\label{eq:rearrangement-regularized-sum}
\end{align}
thereby recovering the classical result
\eqref{eq:sum-of-simple-rearrangements}
through our regularization scheme.

\begin{corollary}
\label{cor:independence-of-cutoff-variable}
The independence of the integrated kernel from $n$ is not
restricted to the interval $(-1,0)$. Indeed, replacing $n$
by an arbitrary real number $a$ in
\eqref{eq:rearranged-kernel-simplified}, we have
\begin{equation}
\label{eq:rearranged-kernel-general-cutoff}
    K_{p,q}(a,x)
    =
    \frac{1}{e^x+1}
    -
    \frac{p e^{-p(a+2)x}}{1-e^{-2px}}
    +
    \frac{q e^{-q(a+2)x}}{1-e^{-2qx}}.
\end{equation}

The preceding argument remains valid for any $a>-2$,
since this condition ensures the exponential decay of
$h_a(t)$ as $t\to\infty$. Hence,
\begin{equation}
\label{eq:cutoff-independent-integrated-kernel}
    \int_{0}^{\infty}K_{p,q}(a,x)\,dx
    =
    \log 2+\frac{1}{2}\log\frac{p}{q},
    \qquad a>-2.
\end{equation}

Consequently, for any continuous function
$f:(-1,0)\to(-2,\infty)$, we obtain
\begin{equation}
\label{eq:rearrangement-general-cutoff-regularization}
    \int_{-1}^{0}
    \left(
        \int_{0}^{\infty}K_{p,q}(f(n),x)\,dx
    \right)\,dn
    =
    \log 2+\frac{1}{2}\log\frac{p}{q}.
\end{equation}

Thus, the resulting value is independent of the choice
of the common cutoff variable within the admissible range,
while retaining its dependence on the relative cutoff
ratio $p/q$.
\end{corollary}

\begin{remark}
\label{rem:rearrangement-order-of-integration}
For the original choice of the cutoff variable $n$,
the same result can also be obtained by performing
the integration with respect to $n$ first, as in
\eqref{eq:rearrangement-regularization-n-first}.

Indeed, integrating the kernel with respect to $n$ yields
\begin{equation}
\label{eq:rearranged-kernel-integrated-in-n}
    \int_{-1}^{0}K_{p,q}(n,x)\,dn
    =
    \frac{1}{e^x+1}
    -
    \frac{1}{x(e^{px}+1)}
    +
    \frac{1}{x(e^{qx}+1)}.
\end{equation}

By Frullani's integral formula, we therefore obtain
\begin{align}
    S_{p,q}
    &=
    \int_{0}^{\infty}
    \left(
        \frac{1}{e^x+1}
        -
        \frac{1}{x(e^{px}+1)}
        +
        \frac{1}{x(e^{qx}+1)}
    \right)\,dx
    \notag\\
    &=
    \log 2+\frac{1}{2}\log\frac{p}{q}.
    \label{eq:rearrangement-reversed-integration-order}
\end{align}

Although the order of integration can be interchanged
for this particular choice of the cutoff, such an
interchange is not necessarily valid for other choices.
\end{remark}

\begin{remark}
\label{rem:mellin-transform-of-rearranged-series}
Writing the averaged kernel in
\eqref{eq:rearranged-kernel-integrated-in-n} as
$\overline{K}_{p,q}(x)$, we have
\begin{equation}
\label{eq:averaged-rearrangement-kernel}
    \overline{K}_{p,q}(x)
    \coloneqq \int_{-1}^{0} K_{p,q}(n,x)\,dn
    =
    \frac{1}{e^x+1}
    +\frac{1}{x}
    \left(
        \frac{1}{e^{qx}+1}
        -\frac{1}{e^{px}+1}
    \right).
\end{equation}
Taking the Mellin transform, we obtain
\begin{equation}
\label{eq:mellin-transform-of-rearranged-series}
\begin{aligned}
    \mathcal{M}\{\overline{K}_{p,q}\}(s)
    &=
    \int_0^\infty x^{s-1}\overline{K}_{p,q}(x)\,dx \\
    &=
    \Gamma(s)\eta(s)
    -(p^{1-s}-q^{1-s})\Gamma(s-1)\eta(s-1).
\end{aligned}
\end{equation}
Although the integral identity above holds for $\Re(s)>0$,
with a removable singularity on the right-hand side at $s=1$,
we restrict our attention to the strip $0<\Re(s)<1$.
For $p\ne q$, this is the region in which the rearranged
series diverges while the Mellin transform of the
exponential kernel converges.

Accordingly, dividing by $\Gamma(s)$, we obtain the
regularized function
\begin{equation}
\label{eq:regularized-rearrangement-function}
    \mathcal{R}_{p,q}(s)
    \coloneqq
    \eta(s)
    -\frac{p^{1-s}-q^{1-s}}{s-1}\eta(s-1),
    \qquad 0<\Re(s)<1.
\end{equation}
This function reflects the structure of the rearrangement
within the present regularization scheme.

Furthermore, since $\eta(0)=1/2$ and
\begin{equation}
\label{eq:rearrangement-gamma-limit}
    \lim_{s\to1}
    \frac{q^{1-s}-p^{1-s}}{s-1}
    =\log\frac{p}{q},
\end{equation}
we recover the conditionally convergent value at $s=1$:
\begin{equation}
\label{eq:rearrangement-mellin-limit}
    \lim_{s\to1}\mathcal{R}_{p,q}(s)
    =\log 2+\frac{1}{2}\log\frac{p}{q}
    =\log\left(2\sqrt{\frac{p}{q}}\right).
\end{equation}

The correction term in
\eqref{eq:averaged-rearrangement-kernel}, when integrated
over $(0,\infty)$, is a particular instance of the classical
Frullani integral (see \cite{Albano2010}):
\begin{equation}
\label{eq:rearrangement-frullani-integral}
    \int_0^\infty \frac{1}{x}
    \left(
        \frac{1}{e^{qx}+1}
        -\frac{1}{e^{px}+1}
    \right)dx
    =\frac{1}{2}\log\frac{p}{q}.
\end{equation}
\end{remark}

\subsubsection{The Dirichlet eta function}
\label{subsubsec:dirichlet-eta-function}

The Dirichlet eta function is defined by
\begin{equation}
\label{eq:dirichlet-eta-definition}
    \eta(s)
    \coloneqq
    \sum_{k=1}^{\infty}\frac{(-1)^{k-1}}{k^s}
    =
    (1-2^{1-s})\zeta(s),
    \qquad \Re(s)>0.
\end{equation}

Since this series is a generalization of the alternating
harmonic series \eqref{eq:alternating-harmonic-series},
its integral representation follows immediately by taking
the Mellin transform of the kernel obtained in
\eqref{eq:alternating-harmonic-kernel-evaluation}:
\begin{equation}
\label{eq:dirichlet-eta-integral}
    \Gamma(s)\eta(s)
    =
    \int_0^\infty \frac{x^{s-1}}{e^x+1}\,dx,
    \qquad \Re(s)>0.
\end{equation}

\subsubsection{The Dirichlet beta function}
\label{subsubsec:dirichlet-beta-function}

The Dirichlet beta function is defined by
\begin{equation}
\label{eq:dirichlet-beta-definition}
    \beta(s)
    \coloneqq
    \sum_{k=1}^{\infty}\frac{(-1)^{k-1}}{(2k-1)^s}
    =
    1-\frac{1}{3^s}+\frac{1}{5^s}-\frac{1}{7^s}+\cdots,
    \qquad \Re(s)>0.
\end{equation}

Following the approach used in
\eqref{eq:alternating-harmonic-regularization} and
\eqref{eq:alternating-harmonic-kernel-evaluation},
we apply the Mellin transform to the exponential kernel.
In this case, the initial terms of the positive and negative
subseries are $e^{-x}$ and $e^{-3x}$, respectively,
with a common ratio of $e^{-4x}$.
By aligning both cutoffs with $n$, we obtain the continuously
extended term counts for the respective subseries:
$(n+3)/4$ and $(n+1)/4$.
Thus, we obtain
\begin{equation}
\label{eq:dirichlet-beta-regularization}
\begin{aligned}
    \beta(s)
    &=
    \frac{1}{\Gamma(s)}
    \int_0^\infty \int_{-1}^{0}
    x^{s-1}
    \left(
        e^{-x}
        \frac{1-e^{-4x\frac{n+3}{4}}}{1-e^{-4x}}
        -
        e^{-3x}
        \frac{1-e^{-4x\frac{n+1}{4}}}{1-e^{-4x}}
    \right)
    dn\,dx \\
    &=
    \frac{1}{\Gamma(s)}
    \int_0^\infty
    x^{s-1}\frac{e^{-x}-e^{-3x}}{1-e^{-4x}}\,dx \\
    &=
    \frac{1}{\Gamma(s)}
    \int_0^\infty
    x^{s-1}\frac{e^{-x}}{1+e^{-2x}}\,dx.
\end{aligned}
\end{equation}

As in the case of the alternating harmonic series, the dependence on $n$
vanishes identically before integration with respect to $n$.

\subsubsection{The Euler--Mascheroni constant via an
alternating sum of zeta values}
\label{subsubsec:euler-mascheroni-alternating-zeta}

The Euler--Mascheroni constant admits the following
conditionally convergent series representation:
\begin{equation}
\label{eq:euler-mascheroni-alternating-zeta}
    \gamma
    =
    \sum_{k=2}^{\infty}(-1)^k\frac{\zeta(k)}{k}
    =
    \frac{\zeta(2)}{2}
    -\frac{\zeta(3)}{3}
    +\frac{\zeta(4)}{4}
    -\frac{\zeta(5)}{5}
    +\cdots.
\end{equation}

To apply our regularization scheme, we employ the following
integral representation of the reciprocal gamma function
at positive integer arguments
(see \cite{Graham1994,WikipediaReciprocalGamma}):
\begin{equation}
\label{eq:reciprocal-gamma-fourier-integral}
    \frac{1}{\Gamma(k+1)}
    =
    \frac{1}{2\pi}
    \int_{-\pi}^{\pi}
    e^{-ikt}e^{e^{it}}\,dt,
    \qquad k\in\mathbb{N}.
\end{equation}

More generally, by Cauchy's integral formula,
for any $r>0$,
\begin{equation}
\label{eq:reciprocal-gamma-scaled-integral}
    \frac{1}{\Gamma(k+1)}
    =
    \frac{1}{2\pi r^k}
    \int_{-\pi}^{\pi}
    e^{-ikt}e^{re^{it}}\,dt.
\end{equation}

Using the standard integral representation of the Riemann
zeta function, we have
\begin{equation}
\label{eq:zeta-over-integer-integral}
\begin{aligned}
    \frac{\zeta(k)}{k}
    &=
    \frac{1}{\Gamma(k+1)}
    \int_0^\infty \frac{x^{k-1}}{e^x-1}\,dx \\
    &=
    \frac{1}{2\pi}
    \int_0^\infty\int_{-\pi}^{\pi}
    \frac{x^{k-1}e^{-ikt}e^{e^{it}}}{e^x-1}
    \,dt\,dx,
    \qquad k\geq 2.
\end{aligned}
\end{equation}

Let
\begin{equation}
\label{eq:alternating-zeta-kernel-variable}
    w\coloneqq xe^{-it}.
\end{equation}
The positive and negative subseries then have initial
kernel terms $we^{-it}$ and $w^2e^{-it}$, respectively,
with a common ratio of $w^2$.
Since the original series starts at $k=2$ rather than $k=1$,
aligning both cutoffs with $n$ yields the continuously
extended numbers of terms $n/2$ and $(n-1)/2$, respectively.

For noninteger powers of $w$, we consistently use the
logarithmic determination
\begin{equation}
\label{eq:alternating-zeta-logarithmic-branch}
    w^\alpha
    \coloneqq
    \exp\bigl(\alpha(\log x-it)\bigr).
\end{equation}
Furthermore, to avoid the poles arising from the geometric
sum, we deform the integration path in $t$ to
\begin{equation}
\label{eq:alternating-zeta-integration-contour}
    \mathcal{C}_x
    \coloneqq
    [-\pi,\pi]-i\log(1+x),
\end{equation}
along which $|w|<1$. This deformation preserves the
integral representation for each integer $k$ in
\eqref{eq:zeta-over-integer-integral}.

Consequently, we obtain
\begin{equation}
\label{eq:euler-mascheroni-alternating-zeta-regularization}
\begin{aligned}
    \gamma
    &=
    \frac{1}{2\pi}
    \int_{-1}^{0}\int_0^\infty\int_{\mathcal{C}_x}
    \frac{e^{-it}e^{e^{it}}}{e^x-1}
    \left(
        w\frac{1-w^n}{1-w^2}
        -
        w^2\frac{1-w^{n-1}}{1-w^2}
    \right)
    dt\,dx\,dn \\
    &=
    \frac{1}{2\pi}
    \int_0^\infty\int_{\mathcal{C}_x}
    \frac{e^{-it}e^{e^{it}}}{e^x-1}
    \frac{w}{1+w}
    \,dt\,dx \\
    &=
    \frac{1}{2\pi}
    \int_0^\infty\int_{\mathcal{C}_x}
    \frac{xe^{-2it}e^{e^{it}}}
    {(e^x-1)(1+xe^{-it})}
    \,dt\,dx \\
    &=
    \int_0^\infty
    \frac{e^{-x}-1+x}{x(e^x-1)}\,dx \\
    &=\gamma.
\end{aligned}
\end{equation}

The cutoff variable $n$ disappears before the final integration.

Although the integral representation
\eqref{eq:reciprocal-gamma-fourier-integral} is valid at
positive integer arguments $k$, its kernel can nevertheless
be employed within the present regularization scheme by
continuously extending the partial-sum expression.
Whether this approach remains applicable to other integral
representations valid only at integer arguments requires
further investigation.

\subsection{Divergent Alternating Series}
\label{subsec:divergent-alternating-series}

In the preceding subsection, we primarily considered
conditionally convergent alternating series.
In all the conditionally convergent examples considered,
we observed that the resulting expressions were independent
of the cutoff variable $n$, either directly or after
integration with respect to the kernel variable.
As discussed earlier, this independence is consistent
with the fact that, for a fixed arrangement of terms,
the limiting sum should not depend on the choice of
an admissible cutoff.

In this subsection, however, we turn our attention to
divergent alternating series.
In Subsection~\ref{subsec:zeta-functions}, we identified
appropriate cutoffs for which the integrated tail contribution
vanishes and used them in our regularization scheme.
Here, rather than explicitly determining the tail
contributions, we seek to obtain regularized values
by exploiting the cancellation of the terms depending
on $n$, in a manner analogous to that employed in
the preceding subsection.

\subsubsection{The alternating series of logarithms}
\label{subsubsec:alternating-series-of-logarithms}

Consider the following divergent alternating series:
\begin{equation}
\label{eq:alternating-logarithmic-series}
    S
    \coloneqq
    \sum_{k=1}^{\infty}(-1)^{k-1}\log k
    =
    \log 1-\log 2+\log 3-\log 4+\cdots.
\end{equation}

Since both the positive and negative subseries have
a spacing of $2$ in their logarithmic arguments,
aligning their cutoffs with $n$ yields the continuously
extended numbers of terms $(n+1)/2$ and $n/2$,
respectively.

Let $(a)_z$ denote the generalized Pochhammer symbol,
defined by
\begin{equation}
\label{eq:generalized-pochhammer-symbol}
    (a)_z\coloneqq\frac{\Gamma(a+z)}{\Gamma(a)}.
\end{equation}

Applying our regularization scheme, we obtain
\begin{equation}
\label{eq:alternating-logarithmic-series-regularization}
\begin{aligned}
    S_{\mathrm{reg}}
    &=
    \int_{-1}^{0}
    \left[
        \sum_{k=1}^{(n+1)/2}\log(2k-1)
        -
        \sum_{k=1}^{n/2}\log(2k)
    \right]dn \\
    &=
    \int_{-1}^{0}
    \left[
        \log\left(
            2^{(n+1)/2}
            \left(\frac12\right)_{(n+1)/2}
        \right)
        -
        \log\left(
            2^{n/2}\Gamma\left(\frac{n}{2}+1\right)
        \right)
    \right]dn \\
    &=
    \int_{-1}^{0}
    \log\left(
        \frac{
            2^{(n+1)/2}\Gamma\left(\frac{n}{2}+1\right)
        }{
            2^{n/2}\Gamma\left(\frac12\right)
            \Gamma\left(\frac{n}{2}+1\right)
        }
    \right)dn \\
    &=
    \int_{-1}^{0}\frac12\log\frac{2}{\pi}\,dn \\
    &=
    \frac12\log\frac{2}{\pi}.
\end{aligned}
\end{equation}

As in the conditionally convergent examples, the dependence
on $n$ vanishes identically before integration with respect
to $n$, despite the divergence of the original series.

This result also coincides with the value
obtained from the derivative of the Dirichlet eta function,
\begin{equation}
\label{eq:alternating-logarithmic-eta-derivative}
    -\eta'(0)=\frac12\log\frac{2}{\pi}.
\end{equation}
The present approach, however, recovers this value directly
without differentiating the Dirichlet eta function.

\subsubsection{The Wallis product}
\label{subsubsec:wallis-product}

The classical Wallis product (see \cite{WeissteinWallis})
is given by
\begin{equation}
\label{eq:wallis-product}
    \frac{\pi}{2}
    =
    \prod_{k=1}^{\infty}
    \frac{(2k)^2}{(2k-1)(2k+1)}.
\end{equation}

Although the Wallis product converges, the
individual logarithmic subseries obtained
by separating its factors are divergent.
Thus, the present regularization scheme can also be applied to
infinite products by taking the logarithm of both sides
and thereby converting them into infinite series.
Taking the logarithm of \eqref{eq:wallis-product}, we obtain
\begin{equation}
\label{eq:logarithmic-wallis-product}
    \log\frac{\pi}{2}
    =
    \sum_{k=1}^{\infty}
    \left(
        2\log(2k)-\log(2k-1)-\log(2k+1)
    \right).
\end{equation}

Since all three subseries have a spacing of $2$,
aligning their cutoffs with $n$ yields the continuously
extended numbers of terms
\begin{equation}
\label{eq:wallis-cutoffs}
    \frac{n}{2},
    \qquad
    \frac{n+1}{2},
    \qquad
    \frac{n-1}{2},
\end{equation}
respectively.

Applying our regularization scheme, we obtain
\begin{equation}
\label{eq:wallis-product-regularization}
\begin{aligned}
    S
    &=
    \int_{-1}^{0}
    \Bigg[
        2\sum_{k=1}^{n/2}\log(2k)
        -
        \sum_{k=1}^{(n+1)/2}\log(2k-1) \\
    &\hspace{3cm}
        -
        \sum_{k=1}^{(n-1)/2}\log(2k+1)
    \Bigg]dn \\
    &=
    \int_{-1}^{0}
    \Bigg[
        2\log\left(
            2^{n/2}\Gamma\left(\frac{n}{2}+1\right)
        \right) \\
    &\hspace{1.5cm}
        -
        \log\left(
            2^{(n+1)/2}
            \left(\frac12\right)_{(n+1)/2}
        \right) \\
    &\hspace{1.5cm}
        -
        \log\left(
            2^{(n-1)/2}
            \left(\frac32\right)_{(n-1)/2}
        \right)
    \Bigg]dn.
\end{aligned}
\end{equation}

By using \eqref{eq:generalized-pochhammer-symbol}
in \eqref{eq:wallis-product-regularization}, we find that
all terms depending on $n$ cancel identically, yielding
\begin{equation}
\label{eq:wallis-product-evaluation}
\begin{aligned}
    S
    &=
    \int_{-1}^{0}
    \log\left(
        \Gamma\left(\frac12\right)
        \Gamma\left(\frac32\right)
    \right)dn \\
    &=
    \int_{-1}^{0}\log\frac{\pi}{2}\,dn \\
    &=
    \log\frac{\pi}{2}.
\end{aligned}
\end{equation}

The logarithmic expression is already independent of $n$.

\subsubsection{Divergent alternating geometric series}
\label{subsubsec:divergent-alternating-geometric-series}

Consider the divergent alternating geometric series
\begin{equation}
\label{eq:divergent-alternating-geometric-series}
    S
    \coloneqq
    \sum_{k=0}^{\infty}ar^k
    =
    a+ar+ar^2+ar^3+\cdots,
    \qquad a>0,\quad r<-1.
\end{equation}

Separating the positive and negative terms, we obtain
two geometric subseries with initial terms $a$ and $-ar$,
respectively, and a common ratio of $r^2$.
Aligning both cutoffs with $n$ gives the continuously extended
term counts $(n+1)/2$ and $n/2$, respectively.

Applying our regularization scheme yields
\begin{equation}
\label{eq:divergent-alternating-geometric-regularization}
\begin{aligned}
    S_{\mathrm{reg}}
    &=
    \int_{-1}^{0}
    \left[
        a\frac{1-(r^2)^{(n+1)/2}}{1-r^2}
        -
        (-ar)\frac{1-(r^2)^{n/2}}{1-r^2}
    \right]dn \\
    &=
    \int_{-1}^{0}
    \frac{a(1+r)}{1-r^2}\,dn \\
    &=
    \frac{a(1+r)}{1-r^2} \\
    &=
    \frac{a}{1-r}.
\end{aligned}
\end{equation}

Here, the terms depending on $n$ cancel identically because
$(r^2)^{1/2}=|r|=-r$ for $r<-1$.
Thus, the present approach recovers the analytic continuation
of the geometric series without explicitly evaluating
the tail contribution.

\begin{remark}
\label{rem:convergent-alternating-geometric-series}
The same calculation applies to the convergent case
$-1<r<0$, yielding the ordinary sum $a/(1-r)$.
Thus, the cancellation of the terms depending on $n$
occurs in both the convergent and divergent cases.
\end{remark}

\subsubsection{Euler's alternating factorial series}
\label{subsubsec:alternating-factorial-series}

Consider Euler's alternating factorial series
(see \cite{ErnvallHytonen2023}):
\begin{equation}
\label{eq:alternating-factorial-series}
\begin{aligned}
    S
    &\coloneqq
    \sum_{k=0}^{\infty}(-1)^k k! \\
    &=
    0!-1!+2!-3!+\cdots \\
    &=
    \Gamma(1)-\Gamma(2)+\Gamma(3)-\Gamma(4)+\cdots.
\end{aligned}
\end{equation}

Using the integral representation of the gamma function,
\begin{equation}
\label{eq:gamma-integral-factorial}
    \Gamma(k)=\int_0^\infty x^{k-1}e^{-x}\,dx,
    \qquad k\geq 1,
\end{equation}
we separate the series into positive and negative subseries
whose kernel terms form geometric progressions with initial
terms $1$ and $x$, respectively, and a common ratio of $x^2$.
Aligning both cutoffs with $n$ gives the continuously extended
term counts $(n+1)/2$ and $n/2$, respectively.

Applying our regularization scheme yields
\begin{equation}
\label{eq:alternating-factorial-regularization}
\begin{aligned}
    S_{\mathrm{reg}}
    &=
    \int_{-1}^{0}\int_0^\infty
    e^{-x}
    \left[
        \frac{1-(x^2)^{(n+1)/2}}{1-x^2}
        -
        x\frac{1-(x^2)^{n/2}}{1-x^2}
    \right]dx\,dn \\
    &=
    \int_{-1}^{0}\int_0^\infty
    e^{-x}\frac{1-x}{1-x^2}\,dx\,dn \\
    &=
    \int_0^\infty \frac{e^{-x}}{1+x}\,dx \\
    &=
    eE_1(1) \\
    &=
    0.596347362323194\ldots,
\end{aligned}
\end{equation}
where $E_1$ denotes the exponential integral,
\begin{equation}
\label{eq:exponential-integral-definition}
    E_1(z)\coloneqq
    \int_z^\infty \frac{e^{-t}}{t}\,dt,
    \qquad z>0.
\end{equation}

The combined kernel is independent of $n$ before the final integration.
The resulting value is known as the Euler--Gompertz constant.

\subsubsection{The series \texorpdfstring{$1-2+3-4+\cdots$}{1-2+3-4+...}}
\label{subsubsec:alternating-natural-number-series}

Consider the divergent alternating series
\begin{equation}
\label{eq:alternating-natural-number-series}
    S
    \coloneqq
    \sum_{k=1}^{\infty}(-1)^{k-1}k
    =
    1-2+3-4+5-6+\cdots.
\end{equation}
This series is a classical example in the theory of
divergent series. Although it is not Ces\`aro summable
of order one, it is Ces\`aro summable of order two,
with the $(C,2)$ sum equal to $1/4$
(see \cite{Hardy1991,WikipediaAlternatingIntegers}).

After separating the positive and negative terms and aligning
both cutoffs with $n$, we obtain the continuously extended
term counts $(n+1)/2$ and $n/2$, respectively.
Applying our regularization scheme, we obtain
\begin{equation}
\label{eq:alternating-natural-number-regularization}
\begin{aligned}
    S_{\mathrm{reg}}
    &=
    \int_{-1}^{0}
    \left(
        \sum_{k=1}^{(n+1)/2}(2k-1)
        -
        \sum_{k=1}^{n/2}2k
    \right)dn \\
    &=
    \int_{-1}^{0}
    \left[
        \left(\frac{n+1}{2}\right)^2
        -
        \frac{n}{2}\left(\frac{n}{2}+1\right)
    \right]dn \\
    &=
    \int_{-1}^{0}\frac14\,dn \\
    &=
    \frac14.
\end{aligned}
\end{equation}

The cutoff dependence cancels before integration with respect to $n$,
and the resulting value agrees with the second-order Ces\`aro sum.

\begin{remark}
Similarly, consider the alternating power series
defined by
\begin{equation}
    S(a)\coloneqq
    \sum_{k=1}^{\infty}(-1)^{k-1}k^a
    =1^a-2^a+3^a-4^a+\cdots.
\end{equation}

Applying the proposed regularization scheme
and using the Bernoulli polynomial representation
of finite power sums, we obtain
\begin{equation}
\begin{aligned}
S_{\mathrm{reg}}(a)
&=
\int_{-1}^{0}
\left[
\sum_{k=1}^{(n+1)/2}(2k-1)^a
-\sum_{k=1}^{n/2}(2k)^a
\right]dn\\
&=
\frac{2^a}{a+1}
\int_{-1}^{0}
\Bigg[
B_{a+1}\left(\frac{n+1}{2}+\frac12\right)
-B_{a+1}\left(\frac12\right)\\
&\qquad\qquad
-B_{a+1}\left(\frac n2+1\right)
+B_{a+1}(1)
\Bigg]dn\\
&=
\frac{2^a}{a+1}
\left[
B_{a+1}(1)-B_{a+1}\left(\frac12\right)
\right]\\
&=
\frac{B_{a+1}
\left[2^a-(-2)^a-1\right]}{a+1},
\end{aligned}
\label{eq:alternating-power-regularization}
\end{equation}
for nonnegative integers $a$.
\end{remark}

\subsubsection{Grandi's series \texorpdfstring{$1-1+1-1+\cdots$}{1-1+1-1+...}}
\label{subsubsec:grandi-series}

Consider Grandi's series
\begin{equation}
\label{eq:grandi-series}
    S
    \coloneqq
    \sum_{k=1}^{\infty}(-1)^{k-1}
    =
    1-1+1-1+\cdots.
\end{equation}
Following the same procedure as in the preceding examples,
we obtain
\begin{equation}
\label{eq:grandi-series-regularization}
\begin{aligned}
    S_{\mathrm{reg}}
    &=
    \int_{-1}^{0}
    \left(
        \sum_{k=1}^{(n+1)/2}1
        -
        \sum_{k=1}^{n/2}1
    \right)dn \\
    &=
    \int_{-1}^{0}
    \left(
        \frac{n+1}{2}-\frac{n}{2}
    \right)dn \\
    &=
    \frac12.
\end{aligned}
\end{equation}

Alternatively, as shown in Paragraph~\ref{par:kernel-cos},
the regularized value of the series
$\sum_{k=1}^{\infty}\cos(kx)$ is $-1/2$, independently
of $x$, provided that $x\notin 2\pi\mathbb{Z}$.
Taking $x=\pi$, we recover
\begin{equation}
\label{eq:grandi-series-cosine-regularization}
    S_{\mathrm{reg}}
    =
    \int_{-1}^{0}
    \left(
        -\sum_{k=1}^{n}\cos(\pi k)
    \right)dn
    =
    \frac12.
\end{equation}

In the present regularization scheme, the partial-sum
expression and the choice of cutoffs play essential roles.
When terms are grouped before constructing the partial
sums, the terms within each group are treated as sharing
the same summation index.
Consequently, each group of the form $(1-1)$ or $(-1+1)$
vanishes before the partial-sum expression is constructed.

Thus, the two grouped series yield
\begin{equation}
\label{eq:grandi-series-grouping-zero}
    (1-1)+(1-1)+(1-1)+\cdots
    =
    0+0+0+\cdots
    =
    0,
\end{equation}
and
\begin{equation}
\label{eq:grandi-series-grouping-one}
    1+(-1+1)+(-1+1)+\cdots
    =
    1+0+0+\cdots
    =
    1,
\end{equation}
respectively.
These values correspond to distinct groupings rather than
to different ordinary sums of the original divergent series.

Furthermore, different representations of the unit term
may lead to different continuously extended partial-sum
expressions. It is therefore of interest to examine whether
the resulting regularized value depends on such
representations.

Since $\Gamma(1)=\Gamma(2)=1$, we consider the following
four representations of Grandi's series.

\medskip
\noindent\textbf{Case 1.}
Consider
\begin{equation}
\label{eq:grandi-gamma-case-one}
    S
    =
    \Gamma(1)-\Gamma(1)+\Gamma(1)-\Gamma(1)+\cdots.
\end{equation}
Using the integral representation of the gamma function,
we obtain
\begin{equation}
\label{eq:grandi-gamma-case-one-evaluation}
\begin{aligned}
    S_{\mathrm{reg}}
    &=
    \int_{-1}^{0}\int_0^\infty
    \left(
        \frac{n+1}{2}e^{-x}
        -
        \frac{n}{2}e^{-x}
    \right)dx\,dn \\
    &=
    \frac12\int_0^\infty e^{-x}\,dx \\
    &=
    \frac12.
\end{aligned}
\end{equation}

\medskip
\noindent\textbf{Case 2.}
Consider
\begin{equation}
\label{eq:grandi-gamma-case-two}
    S
    =
    \Gamma(2)-\Gamma(2)+\Gamma(2)-\Gamma(2)+\cdots.
\end{equation}
Similarly,
\begin{equation}
\label{eq:grandi-gamma-case-two-evaluation}
\begin{aligned}
    S_{\mathrm{reg}}
    &=
    \int_{-1}^{0}\int_0^\infty
    \left(
        \frac{n+1}{2}xe^{-x}
        -
        \frac{n}{2}xe^{-x}
    \right)dx\,dn \\
    &=
    \frac12\int_0^\infty xe^{-x}\,dx \\
    &=
    \frac12.
\end{aligned}
\end{equation}

\medskip
\noindent\textbf{Case 3.}
Consider
\begin{equation}
\label{eq:grandi-gamma-case-three}
    S
    =
    \Gamma(1)-\Gamma(2)+\Gamma(1)-\Gamma(2)+\cdots.
\end{equation}
In this case, we obtain
\begin{equation}
\label{eq:grandi-gamma-case-three-evaluation}
\begin{aligned}
    S_{\mathrm{reg}}
    &=
    \int_{-1}^{0}\int_0^\infty
    \left(
        \frac{n+1}{2}e^{-x}
        -
        \frac{n}{2}xe^{-x}
    \right)dx\,dn \\
    &=
    \frac12
    \int_{-1}^{0}
    \left(
        \int_0^\infty e^{-x}(n-nx+1)\,dx
    \right)dn \\
    &=
    \frac12.
\end{aligned}
\end{equation}
Here, the dependence on $n$ disappears upon integration
with respect to $x$.

\medskip
\noindent\textbf{Case 4.}
Finally, consider
\begin{equation}
\label{eq:grandi-gamma-case-four}
    S
    =
    \Gamma(2)-\Gamma(1)+\Gamma(2)-\Gamma(1)+\cdots.
\end{equation}
We obtain
\begin{equation}
\label{eq:grandi-gamma-case-four-evaluation}
\begin{aligned}
    S_{\mathrm{reg}}
    &=
    \int_{-1}^{0}\int_0^\infty
    \left(
        \frac{n+1}{2}xe^{-x}
        -
        \frac{n}{2}e^{-x}
    \right)dx\,dn \\
    &=
    \frac12
    \int_{-1}^{0}
    \left(
        \int_0^\infty e^{-x}(-n+nx+x)\,dx
    \right)dn \\
    &=
    \frac12.
\end{aligned}
\end{equation}
As in Case~3, integration with respect to $x$ removes
the cutoff dependence.

Although the roles of $\Gamma(1)$ and $\Gamma(2)$
in the positive and negative subseries are interchanged
between Cases~3 and~4, the present regularization scheme
yields the same value of $1/2$ in all four cases.

Furthermore, Grandi's series, represented by
$S_{\mathrm{reg}}(0)$ in
\eqref{eq:alternating-power-regularization},
also yields the regularized value $1/2$.

These examples illustrate that, while different integral
representations may lead to different partial-sum kernels,
the resulting regularized value can remain invariant
under such changes for a given regularization scheme.

\subsubsection{The series \texorpdfstring{$1-1+2-2+3-3+\cdots$}{1-1+2-2+3-3+...}}
\label{subsubsec:paired-natural-number-series}

Consider the divergent series
\begin{equation}
\label{eq:paired-natural-number-series}
    S\coloneqq 1-1+2-2+3-3+\cdots.
\end{equation}
Pairing consecutive odd- and even-indexed terms yields
a grouped series whose sum is zero.
If, however, the terms are treated individually without
grouping, the present regularization scheme yields
\begin{equation}
\label{eq:paired-natural-number-regularization}
\begin{aligned}
    S_{\mathrm{reg}}
    &=
    \int_{-1}^{0}
    \left(
        \sum_{k=1}^{(n+1)/2}k
        -
        \sum_{k=1}^{n/2}k
    \right)dn \\
    &=
    \int_{-1}^{0}
    \left[
        \frac12\frac{n+1}{2}
        \left(\frac{n+1}{2}+1\right)
        -
        \frac12\frac{n}{2}
        \left(\frac{n}{2}+1\right)
    \right]dn \\
    &=
    \int_{-1}^{0}
    \left(\frac{n}{4}+\frac38\right)dn \\
    &=
    \frac14.
\end{aligned}
\end{equation}

Unlike the preceding examples, the dependence on $n$
does not vanish before integration with respect to $n$.
Nevertheless, the resulting value agrees with the finite
part of the Abel generating function
\begin{equation}
\label{eq:paired-natural-number-abel-kernel}
    F(r)
    =
    \sum_{k=1}^{\infty}kr^{2k-2}(1-r)
    =
    \frac{1}{(1-r)(1+r)^2},
    \qquad 0<r<1.
\end{equation}
Although the series is not Abel summable in the classical
sense (see \cite{Hardy1991}), the finite part is given by
\begin{equation}
\label{eq:paired-natural-number-abel-finite-part}
    \lim_{r\to1^-}
    \left(
        F(r)-\frac{1}{4(1-r)}
    \right)
    =
    \frac14.
\end{equation}

\begin{remark}
\label{rem:cutoff-dependence-and-abel-finite-part}
Within the present regularization scheme for alternating
series, the mathematical significance of the residual
dependence on the cutoff variable $n$, the conditions
under which such dependence persists, and its possible
connection with Abel finite-part regularization remain
topics for further investigation.
\end{remark}

\subsubsection{The series \texorpdfstring{$1+0-1+1+0-1+\cdots$}{1+0-1+1+0-1+...}}
\label{subsubsec:alternating-series-with-zero-terms}

Unlike the preceding examples, the following divergent
series contains zero terms within its periodic structure:
\begin{equation}
\label{eq:alternating-series-with-zero-terms}
    S\coloneqq 1+0-1+1+0-1+\cdots.
\end{equation}

The positive, zero, and negative terms occur at indices
$3k-2$, $3k-1$, and $3k$, respectively.
Aligning all three cutoffs with $n$ yields the continuously
extended term counts $(n+2)/3$, $(n+1)/3$, and $n/3$,
respectively.

Applying our regularization scheme, we obtain
\begin{equation}
\label{eq:alternating-zero-terms-regularization}
\begin{aligned}
    S_{\mathrm{reg}}
    &=
    \int_{-1}^{0}
    \left(
        \sum_{k=1}^{(n+2)/3}1
        +
        \sum_{k=1}^{(n+1)/3}0
        -
        \sum_{k=1}^{n/3}1
    \right)dn \\
    &=
    \int_{-1}^{0}
    \left(
        \frac{n+2}{3}+0-\frac{n}{3}
    \right)dn \\
    &=
    \int_{-1}^{0}\frac23\,dn \\
    &=
    \frac23.
\end{aligned}
\end{equation}

The extended partial sums thus reduce to a constant before integration.
The resulting value agrees with the Ces\`aro sum
(see \cite{Waldschmidt2016}) and with the Abel sum of the series.

It is worth noting that the zero terms themselves make no contribution
to the partial sum, but their positions affect the cutoffs
of the remaining terms and hence may alter the resulting
regularized value.

\subsection{Functions Represented by Infinite Series}
\label{subsec:functions-represented-by-infinite-series}
In the preceding subsections, we focused on obtaining
specific regularized values of infinite series.
In this subsection, we extend our approach to the
representation of functions, rather than individual
numerical values, by applying the present regularization
scheme to their infinite series expansions.

\subsubsection{The arctangent function}
\label{subsubsec:arctangent-function}

The arctangent function admits the power series expansion
\begin{equation}
\label{eq:arctangent-series}
    \arctan(x)
    =
    x-\frac{x^3}{3}+\frac{x^5}{5}-\frac{x^7}{7}
    +\cdots,
    \qquad |x|\leq 1,\quad x\neq\pm i.
\end{equation}
Using the exponential kernel, we express this series as
\begin{equation}
\label{eq:arctangent-exponential-kernel}
    \arctan(x)
    =
    \int_0^\infty
    \left(
        xe^{-t}-x^3e^{-3t}+x^5e^{-5t}
        -x^7e^{-7t}+\cdots
    \right)dt.
\end{equation}

Let
\begin{equation}
\label{eq:arctangent-kernel-variable}
    r\coloneqq xe^{-t}.
\end{equation}
Following the regularization procedure employed in the
preceding subsections, we obtain
\begin{equation}
\label{eq:arctangent-regularization}
\begin{aligned}
    \arctan(x)
    &=
    \int_{-1}^{0}\int_0^\infty
    \left(
        r\frac{1-(r^4)^{(n+3)/4}}{1-r^4}
        -
        r^3\frac{1-(r^4)^{(n+1)/4}}{1-r^4}
    \right)dt\,dn.
\end{aligned}
\end{equation}

Since the terms depending on $n$ cancel identically,
we obtain
\begin{equation}
\label{eq:arctangent-kernel-evaluation}
\begin{aligned}
    \arctan(x)
    &=
    \int_0^\infty
    \left(
        r\frac{1-(r^4)^{(n+3)/4}}{1-r^4}
        -
        r^3\frac{1-(r^4)^{(n+1)/4}}{1-r^4}
    \right)dt \\
    &=
    \int_0^\infty\frac{r-r^3}{1-r^4}\,dt \\
    &=
    \int_0^\infty\frac{r}{1+r^2}\,dt \\
    &=
    \int_0^\infty
    \frac{xe^{-t}}{1+x^2e^{-2t}}\,dt.
\end{aligned}
\end{equation}

Although the original power series converges in the
unit disk and on its boundary except at $x=\pm i$,
the resulting integral representation extends to
\begin{equation}
\label{eq:arctangent-complex-domain}
    x\in\mathbb{C}
    \setminus\{iy:y\in\mathbb{R},\ |y|\geq 1\},
\end{equation}
which coincides with the domain of analyticity of
the principal branch of the arctangent function.
For $r\ne0$, we use the logarithmic determination
\[
    (r^4)^\alpha
    \coloneqq \exp\bigl(4\alpha\Log r\bigr),
\]
where a consistent determination of $\Log r$
is chosen.

\subsubsection{The infinite product representation of the sine function}
\label{subsubsec:sine-infinite-product}

In this subsection, we apply the approach introduced in
Section~\ref{subsubsec:wallis-product}, in which an infinite
product is treated by taking the logarithm of both sides,
to the infinite product representation of the sine function:
\begin{equation}
\label{eq:sine-infinite-product}
    \frac{\sin(\pi z)}{\pi z}
    =
    \prod_{k=1}^{\infty}
    \left(1-\frac{z^2}{k^2}\right).
\end{equation}

For $|z|<1$, taking the logarithm of both sides yields
\begin{equation}
\label{eq:sine-infinite-product-logarithm}
    \log\left(\frac{\sin(\pi z)}{\pi z}\right)
    =
    \sum_{k=1}^{\infty}
    \left[
        \log(k-z)+\log(k+z)-2\log k
    \right],
\end{equation}
where the logarithmic branches are chosen consistently.

As in the case of the Wallis product, aligning the cutoffs
of the three subseries with $n$ gives the continuously
extended numbers of terms $n+z$, $n-z$, and $n$,
respectively. Applying our regularization scheme, we obtain
\begin{equation}
\label{eq:sine-infinite-product-regularization}
\begin{aligned}
    &\int_{-1}^{0}
    \left[
        \sum_{k=1}^{n+z}\log(k-z)
        +\sum_{k=1}^{n-z}\log(k+z)
        -2\sum_{k=1}^{n}\log k
    \right]dn \\
    &\quad =
    \int_{-1}^{0}
    \left[
        \log\frac{\Gamma(n+1)}{\Gamma(1-z)}
        +\log\frac{\Gamma(n+1)}{\Gamma(1+z)}
        -2\log\Gamma(n+1)
    \right]dn \\
    &\quad =
    -\int_{-1}^{0}
    \left[
        \log\Gamma(1-z)+\log\Gamma(1+z)
    \right]dn \\
    &\quad =
    -\log\Gamma(1-z)-\log\Gamma(1+z).
\end{aligned}
\end{equation}

Combining \eqref{eq:sine-infinite-product-logarithm}
and \eqref{eq:sine-infinite-product-regularization}, we obtain
\begin{equation}
\label{eq:sine-infinite-product-result}
    \log\left(\frac{\sin(\pi z)}{\pi z}\right)
    =
    -\log\Gamma(1-z)-\log\Gamma(1+z)
    =
    \log\left(
        \frac{1}{\Gamma(1-z)\Gamma(1+z)}
    \right).
\end{equation}

Exponentiating both sides and rearranging yields
\begin{equation}
\label{eq:sine-gamma-reflection-identity}
    \Gamma(1-z)\Gamma(1+z)
    =
    \frac{\pi z}{\sin(\pi z)}.
\end{equation}

Using the recurrence relation $\Gamma(1+z)=z\Gamma(z)$,
we thus recover Euler's reflection formula:
\begin{equation}
\label{eq:euler-reflection-formula}
        \Gamma(z)\Gamma(1-z)
        =
        \frac{\pi}{\sin(\pi z)}.
\end{equation}
By analytic continuation, this identity extends to
$z\in\mathbb{C}\setminus\mathbb{Z}$.

The cutoff dependence cancels before integration with respect to $n$.
The extended partial-sum expression agrees
with the limit of the ordinary partial sums,
since the standard gamma-ratio asymptotics give
\[
    \lim_{N\to\infty}
    \frac{\Gamma(N+1-z)\Gamma(N+1+z)}
         {\Gamma(N+1)^2}
    =1.
\]

\subsubsection{The logarithm of the gamma function}
\label{subsubsec:log-gamma-function}

In this subsection, we extend the approach used to obtain
the Euler--Mascheroni constant in
Section~\ref{subsubsec:euler-mascheroni-alternating-zeta}
to the more general expression $\log\Gamma(1+z)$, whose
series expansion follows from \cite[Eq.~(25.8.7)]{DLMF} with $z$ replaced by $-z$:
\begin{equation}
\label{eq:log-gamma-series}
    \log\Gamma(1+z)
    =
    -\gamma z
    +\sum_{k=2}^{\infty}
    (-1)^k\frac{\zeta(k)}{k}z^k,
    \qquad |z|<1.
\end{equation}

Introducing the factor $z^k$ into
\eqref{eq:zeta-over-integer-integral}, we obtain
\begin{equation}
\label{eq:log-gamma-zeta-kernel}
\begin{aligned}
    \frac{\zeta(k)}{k}z^k
    &=
    \frac{z^k}{\Gamma(k+1)}
    \int_0^\infty
    \frac{x^{k-1}}{e^x-1}\,dx \\
    &=
    \frac{1}{2\pi}
    \int_0^\infty
    \int_{-\pi}^{\pi}
    \frac{z^k x^{k-1}e^{-ikt}e^{e^{it}}}
         {e^x-1}
    \,dt\,dx,
    \qquad k\geq 2.
\end{aligned}
\end{equation}

Let
\begin{equation}
\label{eq:log-gamma-kernel-variable}
    w\coloneqq zxe^{-it}.
\end{equation}

Proceeding in the same manner as in
\eqref{eq:euler-mascheroni-alternating-zeta-regularization},
with the same contour and logarithmic branch convention,
we obtain
\begin{equation}
\label{eq:log-gamma-regularization}
\begin{aligned}
    \log\Gamma(1+z)
    ={}&-\gamma z
    +\frac{1}{2\pi}
    \int_{-1}^{0}
    \int_0^\infty
    \int_{\mathcal{C}_x}
    \frac{ze^{-it}e^{e^{it}}}{e^x-1} \\
    &\qquad\times
    \left[
        w\frac{1-w^n}{1-w^2}
        -w^2\frac{1-w^{n-1}}{1-w^2}
    \right]
    dt\,dx\,dn \\
    ={}&-\gamma z
    +\frac{1}{2\pi}
    \int_0^\infty
    \int_{\mathcal{C}_x}
    \frac{ze^{-it}e^{e^{it}}}{e^x-1}
    \frac{w}{1+w}
    \,dt\,dx \\
    ={}&-\gamma z
    +\frac{1}{2\pi}
    \int_0^\infty
    \int_{\mathcal{C}_x}
    \frac{z^2xe^{-2it}e^{e^{it}}}
         {(e^x-1)(1+zxe^{-it})}
    \,dt\,dx \\
    ={}&-\gamma z
    +\int_0^\infty
    \frac{e^{-zx}-1+zx}{x(e^x-1)}
    \,dx.
\end{aligned}
\end{equation}

We first carry out the derivation for $|z|<1$,
so that $|w|<1$ along the contour $\mathcal{C}_x$.
The resulting integral representation is then
extended by analytic continuation.
Consequently, we recover the integral representation
\begin{equation}
\label{eq:log-gamma-integral-representation}
        \log\Gamma(1+z)
        =
        -\gamma z
        +\int_0^\infty
        \frac{e^{-zx}-1+zx}{x(e^x-1)}
        \,dx,
    \qquad \Re(z)>-1.
\end{equation}

All cutoff-dependent terms cancel before integration with respect to $n$.

Although the original series in \eqref{eq:log-gamma-series}
diverges for $|z|>1$ and at $z=-1$, the resulting integral
representation converges absolutely throughout the
half-plane $\Re(z)>-1$, thereby providing an analytic
continuation of the original series beyond its disk
of convergence.

\section{Regularization and M\"obius Inversion over Multiples}
\label{sec:mobius-inversion-over-multiples}

In this section, we study series involving the M\"obius function
in the context of Dirichlet series. In particular, we apply our
regularization scheme to M\"obius inversion over multiples using
the properties of the cutoffs established in Subsection~\ref{subsec:zeta-functions}.
For the classical inversion formula over multiples and its
convergence conditions, see Loxton and Sanders~\cite[Theorem~2]{LoxtonSanders1980}
and Cohen~\cite[Proposition~10.1.5]{Cohen2007}.

For $a>0$, consider the scaled Dirichlet series
\begin{equation}
\label{eq:mobius-scaled-dirichlet-series}
    f(s,a)
    \coloneqq \sum_{k=1}^{\infty}(ak)^{-s}
    = a^{-s}\zeta(s),
    \qquad \Re(s)>1.
\end{equation}
In the strip $0<\Re(s)<1$, we use $a^{-s}\zeta(s)$ for its
analytic continuation.

We now apply M\"obius inversion over multiples
to $f(s,a)$. For $0<\operatorname{Re}(s)<1$,
we intuitively assume that
\begin{equation}
\label{eq:mobius-inversion-over-multiples}
\begin{aligned}
    \sum_{a=1}^{\infty} \mu(a)\,f(s,a)
    &= 1.
\end{aligned}
\end{equation}

Splitting the series after its $n$th term, as in
\eqref{eq:split-series}, we write
\begin{equation}
\label{eq:mobius-scaled-series-split}
\begin{aligned}
    f(s,a)
    ={}& a^{-s}+(2a)^{-s}+(3a)^{-s}
         +\cdots+(na)^{-s} \\
       &+((n+1)a)^{-s}+((n+2)a)^{-s}+\cdots.
\end{aligned}
\end{equation}
As shown in Corollary~\ref{cor:scaled-cutoff}, the two cutoffs
that yield the regularized value $a^{-s}\zeta(s)$ are $an$
and $-an-a$.

Throughout this section, the value $1$ is understood
as the analytic continuation of the combined
M\"obius inversion expression from $\Re(s)>1$,
rather than as the ordinary sum of its individually
continued terms.

Our starting point is the working assumption that
M\"obius inversion over multiples continues to yield $1$
under the proposed regularization scheme. We use this
assumption to derive candidate identities. We then
examine these identities independently, using Taylor
expansions where applicable, and specify the domains
in which the resulting series converge.

\subsection{Common Cutoffs}
\label{subsec:mobius-common-cutoffs}

\subsubsection{Common Cutoff at \texorpdfstring{$n$}{n}}
\label{subsubsec:mobius-common-cutoff-n}

To compare series with different spacings, we now fix a common
cutoff at $n$, so that the last term of each partial sum is
$n^{-s}$. For $n/a$ a positive integer, the partial sum then
contains $n/a$ terms, and the tail begins at $(n+a)^{-s}$.
Thus the split at the common cutoff takes the form
\begin{equation}
\label{eq:mobius-common-cutoff-split}
\begin{aligned}
    f(s,a)
    ={}& a^{-s}+(2a)^{-s}+(3a)^{-s}+\cdots+n^{-s} \\
       &+(n+a)^{-s}+(n+2a)^{-s}+\cdots.
\end{aligned}
\end{equation}

For a fixed common cutoff $n$, we write
\begin{equation}
\label{eq:mobius-head-tail-decomposition}
    f(s,a)=f_h(s,a)+f_t(s,a),
\end{equation}
where $f_h(s,a)$ denotes the partial sum up to and including
$n^{-s}$, and $f_t(s,a)$ denotes the remaining tail. 
Taking $n$ to be sufficiently large, we align terms
with the same argument for $a=1,2,3$ and obtain the
following expressions for the heads and tails.
\begin{subequations}
\label{eq:mobius-common-cutoff-alignment}
\begin{equation}
\label{eq:mobius-head-alignment}
\setlength{\arraycolsep}{2pt}
\begin{array}{r@{\;}c@{\;}rrrrrrr}
    f_h(s,1) &=&
    1^{-s} & {}+2^{-s} & {}+3^{-s} & {}+4^{-s} & {}+\cdots & {}+n^{-s}\\
    f_h(s,2) &=&
           &    2^{-s} &           & {}+4^{-s} & {}+\cdots & {}+n^{-s}\\
    f_h(s,3) &=&
           &           &    3^{-s} &           & {}+\cdots & {}+n^{-s}
\end{array}
\end{equation}
and
\begin{equation}
\label{eq:mobius-tail-alignment}
\setlength{\arraycolsep}{2pt}
\begin{array}{r@{\;}c@{\;}rrrrl}
    f_t(s,1) &=&
    (n+1)^{-s} & {}+(n+2)^{-s} & {}+(n+3)^{-s} & {}+(n+4)^{-s} & {}+\cdots \\
    f_t(s,2) &=&
               &    (n+2)^{-s} &               & {}+(n+4)^{-s} & {}+\cdots \\
    f_t(s,3) &=&
               &               &    (n+3)^{-s} &               & {}+\cdots .
\end{array}
\end{equation}
\end{subequations}

\begin{lemma}[M\"obius Inversion at a Common Cutoff]
\label{lem:mobius-common-cutoff}
Let $c>-1$. Choose $c^{-s}$ as the last term of each partial sum,
using the continuous extension of the truncation index
to $c/a$ for the series with spacing $a$.
Then M\"obius inversion over multiples leaves only
the term $(c+1)^{-s}$ in the tail:
\begin{equation}
    \sum_{a=1}^{\infty}\mu(a)
    \sum_{k=1}^{\infty}(c+ak)^{-s}
    =(c+1)^{-s}.
    \label{eq:mobius-common-cutoff-tail}
\end{equation}
The identity holds in the ordinary sense for
$\Re(s)>1$.
Outside this region, the right-hand side is
understood as the analytic continuation of
the combined expression.
\end{lemma}

In the following integrated expressions,
$f_h(s,a)$ and $f_t(s,a)$ denote the corresponding
head and tail contributions after integration
with respect to the cutoff variable, unless
otherwise specified.

Expressing the partial-sum contribution $f_h(s,a)$,
whose truncation point corresponds to the term
$n^{-s}$, in terms of the exponential kernel
$e^{-x}$, we obtain
\begin{equation}
\begin{aligned}
f_h(s,a)
&=
\frac{1}{\Gamma(s)}
\int_0^\infty x^{s-1}
\left[
\int_{-1}^{0}
\frac{1-e^{-ax(n/a)}}{e^{ax}-1}
\,dn
\right]dx\\
&=
\frac{1}{\Gamma(s)}
\int_0^\infty x^{s-1}
\left[
\frac{1}{e^{ax}-1}
-\frac{e^x-1}{x(e^{ax}-1)}
\right]dx\\
&=
\frac{1}{\Gamma(s)}
\int_0^\infty x^{s-1}
\frac{x-e^x+1}{x(e^{ax}-1)}
\,dx\\
&=
a^{-s}\zeta(s)
-\frac{a^{-(s-1)}\Gamma(s-1)}{\Gamma(s)}
\left[
\zeta\left(s-1,1-\frac1a\right)
-\zeta(s-1)
\right]\\
&=
a^{-s}\zeta(s)
-\frac{a^{-(s-1)}}{s-1}
\left[
\zeta\left(s-1,1-\frac1a\right)
-\zeta(s-1)
\right].
\end{aligned}
\label{eq:mobius-partial-sum-mellin}
\end{equation}

The two terms in the kernel are kept together
in the critical strip. The evaluation in terms
of the Hurwitz zeta function is understood
through analytic continuation.

For $\operatorname{Re}(s)<1$, we adopt
the limiting convention
\[
\zeta(s-1,0)
\coloneqq
\lim_{q\to0^+}\zeta(s-1,q)
=\zeta(s-1).
\]

In \eqref{eq:mobius-inversion-over-multiples},
we made the heuristic assumption that applying
M\"obius inversion over multiples to $f(s,a)$
yields $1$ in the limiting interpretation
as $n\to\infty$.

Similarly, the alignment of the tail terms
in \eqref{eq:mobius-tail-alignment} suggests
that M\"obius inversion over multiples
applied to $f_t(s,a)$ gives

\begin{equation}
\begin{aligned}
\int_{-1}^{0}
\left[
\sum_{a=1}^{\infty}
\mu(a)f_t(s,a)
\right]dn
&=
\int_{-1}^{0}(n+1)^{-s}\,dn\\
&=-\frac{1}{s-1},
\end{aligned}
\label{eq:mobius-tail-regularization}
\end{equation}
for $0<\operatorname{Re}(s)<1$,
where the tail identity is understood
through analytic continuation.

Consequently, combining
\eqref{eq:mobius-inversion-over-multiples},
\eqref{eq:mobius-head-tail-decomposition},
\eqref{eq:mobius-partial-sum-mellin},
and \eqref{eq:mobius-tail-regularization},
we formally obtain
\begin{equation}
\begin{aligned}
1
&=
\sum_{a=1}^{\infty}\mu(a)f(s,a)\\
&=
\sum_{a=1}^{\infty}\mu(a)
\left[f_h(s,a)+f_t(s,a)\right]\\
&=
\sum_{a=1}^{\infty}\mu(a)
\Bigg[
a^{-s}\zeta(s)\\
&\qquad
-\frac{a^{-(s-1)}}{s-1}
\left[
\zeta\left(s-1,1-\frac1a\right)
-\zeta(s-1)
\right]
\Bigg]
-\frac{1}{s-1}.
\end{aligned}
\label{eq:mobius-inversion-regularized-identity}
\end{equation}

The identity \eqref{eq:mobius-inversion-regularized-identity}
is obtained using the proposed regularization scheme
with the exponential kernel $e^{-x}$, for which
the corresponding Mellin integral converges in
$0<\operatorname{Re}(s)<1$.

Let $\sigma=\Re(s)$, and let $H_a(s)$ denote the expression
in square brackets in the last line of
\eqref{eq:mobius-inversion-regularized-identity}.
By the Taylor expansion of the Hurwitz zeta function,
\[
    H_a(s)
    = -\frac{s\zeta(s+1)}{2a^{s+1}}
      + O_s(a^{-\sigma-2})
    \qquad (a\to\infty),
\]
where $s\zeta(s+1)$ has the limiting value $1$ at $s=0$.
Thus, $\sum_{a=1}^{\infty}\mu(a)H_a(s)$ converges absolutely
for $0<\sigma<1$. Under the Riemann hypothesis,
the Dirichlet series $\sum_{a=1}^{\infty}\mu(a)a^{-(s+1)}$
converges for $\sigma>-1/2$
\cite[Sec.~14.25]{Titchmarsh1986}.
It follows that the grouped series converges conditionally
for $-1/2<\sigma\leq 0$, and the identity extends
throughout $-1/2<\sigma<1$.

The following cancellation is performed at the
level of finite partial sums before taking the
limit, so that the separate convergence of the
two M\"obius series is not required. For $a=1$, the Taylor series is interpreted by taking the limit from within its disk of convergence.

Rearranging \eqref{eq:mobius-inversion-regularized-identity},
we obtain
\begin{equation}
\begin{aligned}
\sum_{a=1}^{\infty}\mu(a)a^{-s}\zeta(s)
&=\frac{s}{s-1}\\
&\quad+\frac{1}{s-1}
\sum_{a=1}^{\infty}\mu(a)a^{-(s-1)}
\left[
\zeta\left(s-1,1-\frac{1}{a}\right)
-\zeta(s-1)
\right].
\end{aligned}
\label{eq:mobius-inversion-rearranged}
\end{equation}

Expanding the Hurwitz zeta function
$\zeta(s-1,1-1/a)$ on the right-hand side of
\eqref{eq:mobius-inversion-rearranged}
in a Taylor series for $a>1$ (cf.~\cite[Eq.~(25.11.10)]{DLMF}),
with $a=1$ understood by the limiting convention above, we obtain
\begin{equation}
\begin{aligned}
\zeta\left(s-1,1-\frac{1}{a}\right)
={}&\zeta(s-1)
+\frac{s-1}{a}\zeta(s)\\
&+\frac{s(s-1)}{2a^2}\zeta(s+1)
+\cdots.
\end{aligned}
\label{eq:mobius-hurwitz-taylor}
\end{equation}

Substituting this expansion into
\eqref{eq:mobius-inversion-rearranged},
the terms involving $a^{-s}\zeta(s)$
cancel on both sides, yielding
\begin{equation}
\begin{aligned}
0
&=\frac{s}{s-1}
+\sum_{a=1}^{\infty}\mu(a)
\Bigg[
\frac{s}{2}a^{-s-1}\zeta(s+1)\\
&\qquad\qquad
+\frac{s(s+1)}{6}a^{-s-2}\zeta(s+2)
+\cdots
\Bigg].
\end{aligned}
\label{eq:mobius-taylor-cancellation}
\end{equation}

For $0<\operatorname{Re}(s)<1$, we use
the classical Dirichlet series identity (see
\cite[Eq.~(27.4.5)]{DLMF})
\begin{equation}
\sum_{a=1}^{\infty}
\frac{\mu(a)}{a^{s+m-1}}
=
\frac{1}{\zeta(s+m-1)},
\qquad m\geq 2.
\label{eq:mobius-dirichlet-cancellation}
\end{equation}

Applying this identity to
\eqref{eq:mobius-taylor-cancellation},
we obtain
\begin{equation}
\begin{aligned}
0
&=\frac{s}{s-1}
+\frac{s}{2}
+\frac{s(s+1)}{6}
+\frac{s(s+1)(s+2)}{24}
+\cdots\\
&=\frac{s}{s-1}
+\sum_{m=2}^{\infty}
\frac{(s)_{m-1}}{m!},
\end{aligned}
\label{eq:mobius-pochhammer-series}
\end{equation}
where $(s)_m$ denotes the rising
Pochhammer symbol.

Using the generalized binomial theorem
(cf.~\cite[Eq.~(4.6.7)]{DLMF}),
we have
\begin{equation}
\sum_{m=2}^{\infty}
\frac{(s)_{m-1}}{m!}
=
\frac{s}{1-s},
\qquad \operatorname{Re}(s)<1.
\label{eq:mobius-pochhammer-sum}
\end{equation}

Consequently,
\begin{equation}
0=\frac{s}{s-1}+\frac{s}{1-s}=0.
\label{eq:mobius-final-consistency}
\end{equation}

Thus, the expansion of
\eqref{eq:mobius-inversion-rearranged}
reduces to an identity, providing a
consistency check for the result
obtained through the proposed
regularization scheme.

\begin{remark}
\label{rem:mobius-inversion-rearranged}
For $\operatorname{Re}(s)<1$, we adopted the
limiting convention
$\zeta(s-1,0)=\zeta(s-1)$ for $a=1$
in \eqref{eq:mobius-inversion-regularized-identity}.
Furthermore, the Taylor expansion in
\eqref{eq:mobius-hurwitz-taylor} shows that
the term $\zeta(s-1)$ cancels with the
corresponding term in the difference of
Hurwitz zeta functions.

If we retain the expression $-1/(s-1)$
for the regularized tail contribution
without explicitly performing the integration
with respect to $n$, the identities
\eqref{eq:mobius-inversion-regularized-identity}
and \eqref{eq:mobius-inversion-rearranged}
can also be expressed in the region
$\operatorname{Re}(s)>1$.

In particular, isolating the term corresponding
to $a=1$, we obtain
\begin{equation}
\begin{aligned}
1
&=\zeta(s)
+\sum_{a=2}^{\infty}\mu(a)
\Bigg[
a^{-s}\zeta(s)\\
&\qquad
-\frac{a^{-(s-1)}}{s-1}
\left[
\zeta\left(s-1,1-\frac1a\right)
-\zeta(s-1)
\right]
\Bigg]\\
&\quad-\frac{1}{s-1},
\end{aligned}
\label{eq:mobius-inversion-extended}
\end{equation}

or, equivalently,

\begin{equation}
\begin{aligned}
\sum_{a=1}^{\infty}
\mu(a)a^{-s}\zeta(s)
&=\frac{s}{s-1}\\
&\quad+\frac{1}{s-1}
\sum_{a=2}^{\infty}\mu(a)a^{-(s-1)}
\left[
\zeta\left(s-1,1-\frac1a\right)
-\zeta(s-1)
\right].
\end{aligned}
\label{eq:mobius-inversion-rearranged-extended}
\end{equation}

The convergence of the series in
\eqref{eq:mobius-inversion-rearranged-extended}
depends on $\operatorname{Re}(s)$.
Both series converge absolutely for
$\operatorname{Re}(s)>1$, and conditionally
for $\operatorname{Re}(s)=1$, with $s\neq1$.
In the strip $1/2<\operatorname{Re}(s)<1$,
their convergence would follow from the
Riemann hypothesis (see \cite[Sec.~14.25]{Titchmarsh1986}).

For $0<\operatorname{Re}(s)<1/2$,
the series diverge when $\zeta(s)\neq0$,
whereas the zeros of $\zeta(s)$ require
separate consideration.
Finally, for $-1<\operatorname{Re}(s)\leq0$,
the terms do not tend to zero,
and hence the series diverge.

Here, the term $-1/(s-1)$ is understood
as the analytically continued expression
of the tail contribution, rather than
as the value of the corresponding improper
integral over $[-1,0]$.
\end{remark}

\subsubsection{Shifted Common Cutoff at \texorpdfstring{$n+b$}{n+b}}
\label{subsubsec:mobius-shifted-common-cutoff}

In Section~\ref{subsubsec:mobius-common-cutoff-n},
we fixed the common truncation point of each
$f_h(s,a)$ at $n^{-s}$ for convenience.
Consequently, each partial sum contains
$n/a$ terms.

However, the preceding argument does not
require the truncation point to be exactly
$n^{-s}$. In particular, the M\"obius inversion
argument used in
\eqref{eq:mobius-tail-regularization}
shows that, regardless of the position of
the common truncation point, the term
immediately following the cutoff survives
after M\"obius inversion over multiples.

In this subsection, we choose the common
truncation point to be $(n+b)^{-s}$,
where $b\geq 0$, and apply the same
procedure as in the preceding subsection.
Each $f_h(s,a)$ then contains
$(n+b)/a$ terms.

Accordingly, \eqref{eq:mobius-partial-sum-mellin}
takes the form
\begin{equation}
\begin{aligned}
f_h(s,a)
&=
\frac{1}{\Gamma(s)}
\int_0^\infty x^{s-1}
\left[
\int_{-1}^{0}
\frac{
1-e^{-ax[(n+b)/a]}
}{
e^{ax}-1
}\,dn
\right]dx\\
&=
\frac{1}{\Gamma(s)}
\int_0^\infty x^{s-1}
\left[
\frac{1}{e^{ax}-1}
-\frac{
e^{-(b-1)x}-e^{-bx}
}{
x(e^{ax}-1)
}
\right]dx\\
&=
\frac{1}{\Gamma(s)}
\int_0^\infty x^{s-1}
\frac{
x-e^{-(b-1)x}+e^{-bx}
}{
x(e^{ax}-1)
}\,dx\\
&=
a^{-s}\zeta(s)
-\frac{a^{-(s-1)}\Gamma(s-1)}
{\Gamma(s)}\\
&\qquad\times
\left[
\zeta\left(s-1,1+\frac{b-1}{a}\right)
-\zeta\left(s-1,1+\frac{b}{a}\right)
\right]\\
&=
a^{-s}\zeta(s)
-\frac{a^{-(s-1)}}{s-1}
\left[
\zeta\left(s-1,1+\frac{b-1}{a}\right)
-\zeta\left(s-1,1+\frac{b}{a}\right)
\right].
\end{aligned}
\label{eq:mobius-shifted-partial-sum-mellin}
\end{equation}

For $\operatorname{Re}(s)<1$, we adopt
the limiting convention
\[
\zeta(s-1,0)
\coloneqq
\lim_{q\to0^+}\zeta(s-1,q)
=\zeta(s-1).
\]

Similarly, M\"obius inversion over multiples
applied to the corresponding tail
$f_t(s,a)$ yields
\[
\sum_{a=1}^{\infty}\mu(a)f_t(s,a)
=(n+b+1)^{-s}.
\]

Applying the proposed regularization scheme,
we obtain
\begin{equation}
\begin{aligned}
&\int_{-1}^{0}
\left[
\sum_{a=1}^{\infty}
\mu(a)f_t(s,a)
\right]dn\\
&\quad=
\int_{-1}^{0}(n+b+1)^{-s}\,dn\\
&\quad=
\frac{
b^{-(s-1)}-(b+1)^{-(s-1)}
}{s-1},
\end{aligned}
\label{eq:mobius-shifted-tail-regularization}
\end{equation}
for $0<\operatorname{Re}(s)<1$,
where the tail identity is understood
through analytic continuation.

Consequently, combining
\eqref{eq:mobius-inversion-over-multiples},
\eqref{eq:mobius-head-tail-decomposition},
\eqref{eq:mobius-shifted-partial-sum-mellin},
and \eqref{eq:mobius-shifted-tail-regularization},
we formally obtain
\begin{equation}
\begin{aligned}
1
&=
\sum_{a=1}^{\infty}\mu(a)f(s,a)\\
&=
\sum_{a=1}^{\infty}\mu(a)
\left[f_h(s,a)+f_t(s,a)\right]\\
&=
\sum_{a=1}^{\infty}\mu(a)
\Bigg\{
a^{-s}\zeta(s)\\
&\qquad
-\frac{a^{-(s-1)}}{s-1}
\left[
\zeta\left(s-1,1+\frac{b-1}{a}\right)
-\zeta\left(s-1,1+\frac{b}{a}\right)
\right]
\Bigg\}\\
&\quad+
\frac{
b^{-(s-1)}-(b+1)^{-(s-1)}
}{s-1}.
\end{aligned}
\label{eq:mobius-shifted-regularized-identity}
\end{equation}

For fixed $b\geq 0$, let $H_{a,b}(s)$ denote the expression
in braces in the last line of
\eqref{eq:mobius-shifted-regularized-identity}.
The corresponding Taylor expansion gives
\[
    H_{a,b}(s)
    = s\left(b-\tfrac12\right)\zeta(s+1)a^{-s-1}
      + O_{s,b}(a^{-\sigma-2})
    \qquad (a\to\infty).
\]
For $b\ne\tfrac12$, the grouped M\"obius series converges
absolutely for $0<\sigma<1$ and, under the Riemann hypothesis,
conditionally for $-1/2<\sigma\leq 0$. The identity therefore
extends throughout $-1/2<\sigma<1$ under this hypothesis.

For $b=\tfrac12$, the coefficient of $a^{-s-1}$ vanishes
because $\int_{-1}^{0}(n+\tfrac12)\,dn=0$. Hence
$H_{a,1/2}(s)=O_s(a^{-\sigma-2})$.
The grouped M\"obius series then converges absolutely
and locally uniformly throughout $-1<\sigma<1$,
so the identity extends to this strip without assuming
the Riemann hypothesis.

For $b<0$, the individual Mellin integrals
may fail to converge. Nevertheless, expressing
both the head and tail contributions through
the same exponential kernel and combining
them before integration leads to an exact
cancellation of the $b$-dependent terms,
leaving the kernel $e^{-x}$.
This observation suggests a possible extension
to $b<0$, although the validity of the
separated representation requires
further justification.

For $b>0$, the shifted identity ~\eqref{eq:mobius-shifted-regularized-identity} can also be
expressed in the region $\Re(s)>1$.
The case $b=0$ is treated separately using
the limiting convention in
Remark~\ref{rem:mobius-inversion-rearranged}.

In particular, we obtain
\begin{equation}
\begin{aligned}
1
&=
\sum_{a=1}^{\infty}\mu(a)
\Bigg[
a^{-s}\zeta(s)\\
&\qquad
-\frac{a^{-(s-1)}}{s-1}
\left[
\zeta\left(s-1,1+\frac{b-1}{a}\right)
-\zeta\left(s-1,1+\frac{b}{a}\right)
\right]
\Bigg]\\
&\quad+
\frac{b^{-(s-1)}-(b+1)^{-(s-1)}}{s-1},
\end{aligned}
\label{eq:mobius-shifted-extended}
\end{equation}
or, equivalently,
\begin{equation}
\begin{aligned}
\sum_{a=1}^{\infty}
\mu(a)a^{-s}\zeta(s)
&=
1-\frac{
b^{-(s-1)}-(b+1)^{-(s-1)}
}{s-1}\\
&\quad+
\frac{1}{s-1}
\sum_{a=1}^{\infty}
\mu(a)a^{-(s-1)}\\
&\qquad\times
\left[
\zeta\left(s-1,1+\frac{b-1}{a}\right)
-\zeta\left(s-1,1+\frac{b}{a}\right)
\right].
\end{aligned}
\label{eq:mobius-shifted-rearranged-extended}
\end{equation}

For each fixed $b>0$, the series in
\eqref{eq:mobius-shifted-rearranged-extended}
have the same convergence behavior as those in
\eqref{eq:mobius-inversion-rearranged-extended}.
Indeed, as $a\to\infty$, we have
\[
\begin{aligned}
&\frac{a^{-(s-1)}}{s-1}
\left[
\zeta\left(s-1,1+\frac{b-1}{a}\right)
-\zeta\left(s-1,1+\frac{b}{a}\right)
\right]\\
&\qquad=
a^{-s}\zeta(s)
+O_{s,b}\left(a^{-\operatorname{Re}(s)-1}\right).
\end{aligned}
\]
Thus, the convergence conditions discussed
following \eqref{eq:mobius-inversion-rearranged-extended}
apply here as well, with the zeros of $\zeta(s)$
treated separately.

In particular, taking the limit $b\to0^+$
in \eqref{eq:mobius-shifted-regularized-identity}
recovers \eqref{eq:mobius-inversion-regularized-identity}.

On the other hand, setting $b=1$ in
\eqref{eq:mobius-shifted-rearranged-extended},
we obtain
\begin{equation}
\begin{aligned}
\sum_{a=1}^{\infty}
\mu(a)a^{-s}\zeta(s)
&=
\frac{
s-2+2^{-(s-1)}
}{s-1}\\
&\quad+
\frac{1}{s-1}
\sum_{a=1}^{\infty}
\mu(a)a^{-(s-1)}\\
&\qquad\times
\left[
\zeta\left(s-1\right)
-\zeta\left(s-1,1+\frac{1}{a}\right)
\right].
\end{aligned}
\label{eq:mobius-shifted-b1}
\end{equation}

This choice of the truncation point avoids
the occurrence of the Hurwitz zeta function
with second argument zero at $a=1$.

Setting $b=\frac12$ in
\eqref{eq:mobius-shifted-rearranged-extended},
the difference of Hurwitz zeta functions
on the right-hand side takes the form
\begin{equation}
\begin{aligned}
F_{a,1/2}(s)
&\coloneqq
\zeta(s-1,1-r)-\zeta(s-1,1+r),
\\
r&\coloneqq\frac{1}{2a}.
\end{aligned}
\label{eq:mobius-half-shift-definition}
\end{equation}
Using the recurrence relation
(cf.~\cite[Eq.~(25.11.3)]{DLMF})
\[
\zeta(s-1,1+r)
=
\zeta(s-1,r)-r^{-(s-1)},
\]
we obtain
\begin{equation}
\begin{aligned}
F_{a,1/2}(s)
={}&r^{-(s-1)}
+\zeta(s-1,1-r)
-\zeta(s-1,r).
\end{aligned}
\label{eq:mobius-half-shift-recurrence}
\end{equation}

Applying the Fourier series expansion of
the Hurwitz zeta function (cf.~\cite[Eq.~(25.11.9)]{DLMF}), valid for
$\operatorname{Re}(s-1)<1$, yields
\begin{equation}
\begin{aligned}
F_{a,1/2}(s)
={}&(2a)^{s-1}\\
&-4\Gamma(2-s)(2\pi)^{s-2}
\sin\left(\frac{\pi s}{2}\right)
\sum_{k=1}^{\infty}
\frac{\sin(k\pi/a)}{k^{2-s}}.
\end{aligned}
\label{eq:mobius-half-shift-fourier}
\end{equation}

Substituting
\eqref{eq:mobius-half-shift-fourier}
into
\eqref{eq:mobius-shifted-rearranged-extended},
we obtain
\begin{equation}
\begin{aligned}
&\sum_{a=1}^{\infty}
\mu(a)a^{-s}\zeta(s)\\
&=
1-\frac{
(1/2)^{1-s}-(3/2)^{1-s}
}{s-1}\\
&\quad+
\sum_{a=1}^{\infty}\mu(a)
\Bigg[
\frac{2^{s-1}}{s-1}\\
&\qquad+
4a^{-(s-1)}\Gamma(1-s)
(2\pi)^{s-2}
\sin\left(\frac{\pi s}{2}\right)
\sum_{k=1}^{\infty}
\frac{\sin(k\pi/a)}{k^{2-s}}
\Bigg].
\end{aligned}
\label{eq:mobius-half-shift-fourier-identity}
\end{equation}

Finally, using the functional equation
of the Riemann zeta function (see \cite[Eq.~(25.4.2)]{DLMF}),
\[
\zeta(s)
=
2(2\pi)^{s-1}
\Gamma(1-s)
\sin\left(\frac{\pi s}{2}\right)
\zeta(1-s),
\]
we arrive at
\begin{equation}
\begin{aligned}
&\sum_{a=1}^{\infty}
\mu(a)a^{-s}\zeta(s)\\
&=
1-\frac{
(1/2)^{1-s}-(3/2)^{1-s}
}{s-1}\\
&\quad+
\sum_{a=1}^{\infty}\mu(a)
\Bigg[
\frac{2^{s-1}}{s-1}\\
&\qquad+
\frac{a^{-(s-1)}}{\pi}
\frac{\zeta(s)}{\zeta(1-s)}
\sum_{k=1}^{\infty}
\frac{\sin(k\pi/a)}{k^{2-s}}
\Bigg].
\end{aligned}
\label{eq:mobius-half-shift-final}
\end{equation}

Using the polylogarithm representation
(cf.~\cite[Eq.~(25.12.10)]{DLMF})
\begin{equation}
\begin{aligned}
\sum_{k=1}^{\infty}
\frac{\sin(k\pi/a)}{k^{2-s}}
=
\frac{1}{2i}
\Big[
&\operatorname{Li}_{2-s}(e^{i\pi/a})\\
-&\operatorname{Li}_{2-s}(e^{-i\pi/a})
\Big],
\end{aligned}
\label{eq:mobius-half-shift-polylog}
\end{equation}
we may rewrite
\eqref{eq:mobius-half-shift-final} as
\begin{equation}
\begin{aligned}
&\sum_{a=1}^{\infty}
\mu(a)a^{-s}\zeta(s)\\
&=
1-\frac{
(1/2)^{1-s}-(3/2)^{1-s}
}{s-1}\\
&\quad+
\sum_{a=1}^{\infty}\mu(a)
\Bigg[
\frac{2^{s-1}}{s-1}\\
&\qquad+
\frac{a^{-(s-1)}}{2\pi i}
\frac{\zeta(s)}{\zeta(1-s)}
\Big(
\operatorname{Li}_{2-s}(e^{i\pi/a})\\
&\hspace{105pt}
-\operatorname{Li}_{2-s}(e^{-i\pi/a})
\Big)
\Bigg].
\end{aligned}
\label{eq:mobius-half-shift-polylog-identity}
\end{equation}

At nontrivial zeros of $\zeta(1-s)$,
the quotient $\zeta(s)/\zeta(1-s)$ is
understood by analytic continuation using
the functional equation.
The corresponding singularities in the
critical strip are removable.

For $b=\frac12$, the polylogarithmic
representation preserves the convergence
behavior of the outer M\"obius series
discussed following
\eqref{eq:mobius-inversion-rearranged-extended}.
Indeed, the corresponding Hurwitz zeta
difference satisfies
\[
\begin{aligned}
&\frac{a^{1-s}}{s-1}
\left[
\zeta\left(s-1,1-\frac{1}{2a}\right)
-\zeta\left(s-1,1+\frac{1}{2a}\right)
\right]\\
&\qquad=
a^{-s}\zeta(s)
+O_s\left(a^{-\operatorname{Re}(s)-2}\right)
\end{aligned}
\]
as $a\to\infty$.
Consequently, the same convergence
conditions apply, provided that the terms
within each summand are kept together.

\begin{remark}
\label{rem:mobius-half-shift-mertens}
Expressing both sides of
\eqref{eq:mobius-half-shift-polylog-identity}
in terms of partial sums truncated at $N$,
we obtain, within the corresponding
convergence region,
\begin{equation}
\label{eq:mobius-half-shift-mertens}
\begin{aligned}
&\lim_{N\to\infty}
\sum_{a=1}^{N}\mu(a)a^{-s}\zeta(s)\\
&=
1-\frac{(1/2)^{1-s}-(3/2)^{1-s}}{s-1}\\
&\quad+
\lim_{N\to\infty}
\Bigg[
\frac{2^{s-1}}{s-1}M(N)\\
&\qquad+
\frac{\zeta(s)}{2\pi i\,\zeta(1-s)}
\sum_{a=1}^{N}\mu(a)a^{1-s}\\
&\qquad\quad\times
\Big(
\operatorname{Li}_{2-s}(e^{i\pi/a})
-\operatorname{Li}_{2-s}(e^{-i\pi/a})
\Big)
\Bigg],
\end{aligned}
\end{equation}
where
\[
M(N)\coloneqq\sum_{a=1}^{N}\mu(a)
\]
denotes the Mertens function.

Although the Mertens function appears explicitly
in \eqref{eq:mobius-half-shift-mertens},
the two terms inside the brackets must be
considered together when taking the limit,
since their leading contributions cancel.
Thus, the convergence of the combined
expression does not imply the separate
convergence of its constituent terms.
\end{remark}

\subsubsection{General Common Cutoff Functions}
\label{subsubsec:mobius-general-common-cutoffs}

In Section~\ref{subsubsec:mobius-shifted-common-cutoff},
we applied M\"obius inversion over multiples using the
shifted common cutoff $n+b$. The case $b=1/2$ showed that
the shift can be nonintegral. We now consider a general
common cutoff $g(n)$, meaning that the same function $g$
is used for every spacing $a$.

With this choice, the last term of each head is
$g(n)^{-s}$ for positive $g(n)$, and the corresponding
truncation index is $g(n)/a$. Using the exponential
kernel $e^{-x}$ and extending the finite geometric sum
in its upper index, we obtain
\begin{equation}
\begin{aligned}
    f_h(s,a)
    &=
    \frac{1}{\Gamma(s)}
    \int_0^\infty x^{s-1}
    \left[
        \int_{-1}^{0}
        \frac{1-e^{-xg(n)}}{e^{ax}-1}\,dn
    \right]dx.
\end{aligned}
\label{eq:mobius-fixed-cutoff-head-kernel}
\end{equation}

For each fixed $n$, we use the divisor-sum argument
underlying Lemma~\ref{lem:mobius-common-cutoff} with $c=g(n)$.
The same argument applies whenever $g(n)>-1$ and
yields the tail contribution $(g(n)+1)^{-s}$.

As in the preceding subsection, we continue the resulting
expression in $s$. The integrated tail contribution is
therefore
\begin{equation}
    \int_{-1}^{0}(g(n)+1)^{-s}\,dn.
\label{eq:mobius-fixed-cutoff-tail}
\end{equation}

To express the head in terms of the Hurwitz zeta function,
we rewrite its kernel as
\[
    \frac{1-e^{-xg(n)}}{e^{ax}-1}
    =
    \frac{e^{-ax}-e^{-(a+g(n))x}}{1-e^{-ax}}.
\]
The Mellin representation of the difference then gives
\begin{equation}
    f_h(s,a)
    =
    a^{-s}
    \left[
        \zeta(s)
        -\int_{-1}^{0}
        \zeta\left(s,1+\frac{g(n)}{a}\right)\,dn
    \right].
\label{eq:mobius-fixed-cutoff-head-hurwitz}
\end{equation}

Combining \eqref{eq:mobius-fixed-cutoff-head-hurwitz}
and \eqref{eq:mobius-fixed-cutoff-tail}, we obtain
\begin{equation}
\begin{aligned}
    1
    &=
    \sum_{a=1}^{\infty}\mu(a)a^{-s}
    \left[
        \zeta(s)
        -\int_{-1}^{0}
        \zeta\left(s,1+\frac{g(n)}{a}\right)\,dn
    \right]\\
    &\quad+
    \int_{-1}^{0}(g(n)+1)^{-s}\,dn.
\end{aligned}
\label{eq:mobius-fixed-cutoff-identity}
\end{equation}
Here we work in the strip $0<\operatorname{Re}(s)<1$
and assume that the indicated integrals converge and
that the required interchanges are justified.

We now give a direct proof of
\eqref{eq:mobius-fixed-cutoff-identity}.

\begin{proposition}
\label{prop:mobius-fixed-cutoff}
Let $0<\operatorname{Re}(s)<1$. For every real $x>-1$,
\begin{equation}
    \sum_{a=1}^{\infty}\mu(a)a^{-s}
    \left[
        \zeta(s)-\zeta\left(s,1+\frac{x}{a}\right)
    \right]
    +(1+x)^{-s}=1.
    \label{eq:mobius-pointwise-cutoff}
\end{equation}
Consequently, \eqref{eq:mobius-fixed-cutoff-identity}
holds for every bounded measurable cutoff function
$g\colon(-1,0)\to(-1,\infty)$ satisfying
\[
    \int_{-1}^{0}(1+g(n))^{-\operatorname{Re}(s)}\,dn
    <\infty.
\]
\end{proposition}

\begin{proof}
Let
\[
H_s(x)
\coloneqq
\sum_{a=1}^{\infty}\mu(a)a^{-s}
\left[
\zeta(s)-\zeta\left(s,1+\frac{x}{a}\right)
\right].
\]

Using the Hurwitz zeta derivative formula
\cite[Eq.~(25.11.17)]{DLMF},
\[
    \frac{d}{dx}\zeta\left(s,1+\frac{x}{a}\right)
    =-\frac{s}{a}\zeta\left(s+1,1+\frac{x}{a}\right),
\]
we obtain
\[
\begin{aligned}
    H_s'(x)
    &=s\sum_{a=1}^{\infty}\mu(a)
      \sum_{k=1}^{\infty}(ak+x)^{-(s+1)}\\
    &=s\sum_{m=1}^{\infty}(m+x)^{-(s+1)}
      \sum_{a\mid m}\mu(a)\\
    &=s(1+x)^{-(s+1)}.
\end{aligned}
\]
On each compact subinterval of $(-1,\infty)$, comparison with
$\sum_{a,k\geq1}(ak)^{-1-\operatorname{Re}(s)}$ establishes absolute
and uniform convergence of the differentiated double series.
This justifies termwise differentiation and regrouping by $m=ak$,
using the classical divisor-sum identity for the M\"obius function
(see \cite[Eq.~(27.5.2)]{DLMF}).

Integrating with respect to $x$ gives
\[
    H_s(x)=-(1+x)^{-s}+C.
\]
Since $\zeta(s,1)=\zeta(s)$, every summand in $H_s(0)$
vanishes. Hence $C=1$, proving
\eqref{eq:mobius-pointwise-cutoff}.

Finally, substituting $x=g(n)$ and integrating with
respect to $n$ over $[-1,0]$, we obtain
\[
\begin{aligned}
    1
    &=\int_{-1}^{0}
      \left[H_s(g(n))+(1+g(n))^{-s}\right]dn\\
    &=\sum_{a=1}^{\infty}\mu(a)a^{-s}
      \left[
          \zeta(s)-\int_{-1}^{0}
          \zeta\left(s,1+\frac{g(n)}{a}\right)\,dn
      \right]
      +\int_{-1}^{0}(1+g(n))^{-s}\,dn.
\end{aligned}
\]
For bounded $g$, the summands with $a\geq2$ are
uniformly $O_{s,g}(a^{-1-\operatorname{Re}(s)})$.
The stated integrability condition handles the
$a=1$ term and the tail. This proves
\eqref{eq:mobius-fixed-cutoff-identity}.
\end{proof}

This proposition provides an independent
justification of the combined regularized
identities obtained in the preceding subsections
for $0<\Re(s)<1$, without assuming the Riemann
hypothesis.
The Riemann hypothesis becomes relevant when
the combined M\"obius series is separated into
individual Dirichlet series.

\subsection{Spacing-Dependent Cutoff Shifts}
\label{subsec:mobius-spacing-dependent-shifts}

In the preceding subsection, we used a common cutoff $g(n)$
for all spacings $a$. Applying M\"obius inversion over
multiples to the corresponding tails yielded the single
term $(g(n)+1)^{-s}$.

In this subsection, we allow the cutoff for each series
$f(s,a)$ to depend on its spacing $a$. We denote this
cutoff by $g_a(n)$ and examine M\"obius inversion over
multiples in this setting using the proposed
regularization scheme.

We now take $n$ as the reference cutoff and shift it by $ca$,
where $c$ is fixed across all spacings $a$. The resulting
cutoff is $g_a(n)=n+ca$, with truncation index $n/a+c$.

For example, when $c=1$, the heads take the form
\[
\begin{gathered}
    f_h(s,1)=\cdots+n^{-s}+(n+1)^{-s},\\
    f_h(s,2)=\cdots+n^{-s}+(n+2)^{-s},\\
    f_h(s,3)=\cdots+n^{-s}+(n+3)^{-s},
\end{gathered}
\]
and the corresponding tails are
\[
\begin{gathered}
    f_t(s,1)=(n+2)^{-s}+(n+3)^{-s}+\cdots,\\
    f_t(s,2)=(n+4)^{-s}+(n+6)^{-s}+\cdots,\\
    f_t(s,3)=(n+6)^{-s}+(n+9)^{-s}+\cdots.
\end{gathered}
\]

Here, all rows share the reference cutoff $n$, and the
shift $ca$ advances the truncation index by $c$ in every
row. For $c=1$, transferring the last term $(n+a)^{-s}$
from each head to its tail restores the arrangement in
\eqref{eq:mobius-head-alignment} and
\eqref{eq:mobius-tail-alignment}. Hence, by
Lemma~\ref{lem:mobius-common-cutoff},
\[
    \sum_{a=1}^{\infty}\mu(a)
    \left[(n+a)^{-s}+f_t(s,a)\right]
    =(n+1)^{-s}.
\]

The truncation index is now $n/a+c$, whereas the index in
Section~\ref{subsubsec:mobius-shifted-common-cutoff}
was $n/a+b/a$. We may therefore set $b=ac$ in
\eqref{eq:mobius-shifted-partial-sum-mellin} for each $a$.
For $c=1$, subtracting the transferred term from the head
and using the common-cutoff tail gives
\begin{equation}
\begin{aligned}
    1
    &=\sum_{a=1}^{\infty}\mu(a)
    \Bigg[
        a^{-s}\zeta(s)
        -\frac{a^{-(s-1)}}{s-1}
        \left[
            \zeta\left(s-1,2-\frac1a\right)
            -\zeta(s-1,2)
        \right]\\
    &\hspace{65pt}
        -\int_{-1}^{0}(n+a)^{-s}\,dn
    \Bigg]
    +\int_{-1}^{0}(n+1)^{-s}\,dn.
\end{aligned}
\label{eq:mobius-spacing-shift-one}
\end{equation}

More generally, for a positive integer $c$, the shift
adds the $c$ terms $(n+ja)^{-s}$, $1\leq j\leq c$, to
each head. Transferring these terms to the corresponding
tail gives
\begin{equation}
\begin{aligned}
    1
    &=\sum_{a=1}^{\infty}\mu(a)
    \Bigg[
        a^{-s}\zeta(s)
        -\frac{a^{-(s-1)}}{s-1}
        \left[
            \zeta\left(s-1,1+c-\frac1a\right)
            -\zeta(s-1,1+c)
        \right]\\
    &\hspace{65pt}
        -\sum_{j=1}^{c}\int_{-1}^{0}(n+ja)^{-s}\,dn
    \Bigg]
    +\int_{-1}^{0}(n+1)^{-s}\,dn.
\end{aligned}
\label{eq:mobius-spacing-shift-integer}
\end{equation}
For each $a$, the subtraction restores the original head
at cutoff $n$. The grouped series therefore has the same
convergence properties as in
\eqref{eq:mobius-inversion-regularized-identity}.

To extend the expression in $c$, we use the shift relation
for the Hurwitz zeta function (cf.~\cite[Eq.~(25.11.4)]{DLMF}),
\[
    \sum_{j=1}^{c}(n+ja)^{-s}
    =a^{-s}\left[
        \zeta\left(s,1+\frac{n}{a}\right)
        -\zeta\left(s,1+c+\frac{n}{a}\right)
    \right],
    \qquad c\in\mathbb{Z}_{>0}.
\]
The right-hand side provides an analytic continuation
of the finite-sum expression in $c$. With this
interpretation, we obtain
\begin{equation}
\begin{aligned}
    1
    &=\sum_{a=1}^{\infty}\mu(a)
    \Bigg[
        a^{-s}\zeta(s)
        -\frac{a^{-(s-1)}}{s-1}
        \left[
            \zeta\left(s-1,1+c-\frac1a\right)
            -\zeta(s-1,1+c)
        \right]\\
    &\qquad
        -a^{-s}\int_{-1}^{0}
        \left[
            \zeta\left(s,1+\frac{n}{a}\right)
            -\zeta\left(s,1+c+\frac{n}{a}\right)
        \right]dn
    \Bigg]
    +\int_{-1}^{0}(n+1)^{-s}\,dn.
\end{aligned}
\label{eq:mobius-spacing-shift-complex}
\end{equation}
For complex $c$, we first assume $\Re(c)>0$
and use consistent logarithmic determinations.
Since the $c$-dependent terms cancel for each
$a$, the combined expression admits analytic
continuation beyond this region.
This continuation need not be valid for the
individual terms separately.

\section{Conclusion}
\label{sec:conclusion}

In this paper, we have proposed a regularization scheme based on
extending finite partial sums to a continuous upper limit \(n\)
and integrating the resulting expression with respect to \(n\)
from \(-1\) to \(0\). Splitting a series at a chosen cutoff allows
us to examine the contributions of the partial sum and the tail
separately. Our emphasis has been on showing how this procedure
recovers known regularized values and representations of classical
functions.

Most of our Mellin transform examples use the exponential kernel
\(e^{-x}\) and focus on the critical strip
\(0<\operatorname{Re}(s)<1\). The scheme also applies to other
kernels, and the choice of kernel can change the strip of
convergence of the resulting integral representation.

A natural question for further work is how to choose a cutoff
when no explicit expression for the tail is available, as may
occur for \(q\)-series and hypergeometric series. A criterion
for determining whether the integrated tail vanishes, together
with a method for evaluating it when it persists, would help
extend the scheme to a wider class of divergent series.
Establishing general hypotheses under which the scheme is valid
remains a further objective.

\section*{Acknowledgements}
The author used ChatGPT (OpenAI) to search the literature,
cross-check results against published work, help verify
mathematical formulas, and assist with translation.
Wolfram|Alpha was used to obtain formulas for partial sums. MATLAB was used for numerical verification.
The author takes full responsibility for all
statements, proofs, calculations, and references presented in this paper.

\end{document}